\documentclass[reqno, a4paper,11pt]{amsart}
\usepackage[english]{babel}
\usepackage[utf8]{inputenc}

\usepackage[dvipsnames]{xcolor}
\usepackage{enumerate}
\usepackage{amsthm,amssymb,mathrsfs}
\usepackage{amsmath}
\usepackage{graphicx,epsfig}
\usepackage{hyperref}
\usepackage{amsfonts, mathtools, subfig, makebox, dsfont, bm}
\usepackage{comment}
\usepackage{amsbsy}

\hypersetup{
    colorlinks=true, % Rimuove i riquadri e colora il testo
    linkcolor=NavyBlue,  % Colore dei riferimenti interni (equazioni, sezioni, teoremi)
    citecolor=NavyBlue,  % Colore delle citazioni bibliografiche
    urlcolor=NavyBlue    % Colore dei link esterni (siti web)
}

\allowdisplaybreaks[1]

\def\C{{\mathbb{C}}}
\def\a{{\bm{a}}}
\def\R{{\mathbb{R}}}

\def\N{\mathbb N}

\def\K{\mathbb K}

\newtheorem{theo}{Theorem}[section]
\newtheorem{lemma}[theo]{Lemma}
\newtheorem{prop}[theo]{Proposition}

\newtheorem{cor}[theo]{Corollary}

\newtheorem{hyp}[theo]{Hypothesis}
\newtheorem{hyps}[theo]{Hypotheses}

\theoremstyle{definition}

\newtheorem{rem}[theo]{Remark}

\def\f{\bm{f}}

\def\uu{\bm{u}}

\def\eps{\varepsilon}

\def\notag{\nonumber}

\newcommand{\D}{\nabla}

\newcommand{\abs}[1]{\left\vert#1\right\vert}

\DeclareMathOperator*{\esssup}{ess\,sup}

\DeclareMathOperator{\re}{\mathrm{Re}}

\allowdisplaybreaks

\begin{document}
\numberwithin{equation}{section}

\title[Magnetic Schr\"odinger operators with nonsymmetric matrix potentials]{Magnetic Schr\"odinger operators with nonsymmetric matrix potentials: maximal inequalities and generation results}

\author[D. Addona]{Davide Addona}
\author[V. Leone]{Vincenzo Leone}
\author[L. Lorenzi]{Luca Lorenzi}

%\footnote{Corresponding author.}
\address{D. Addona, V. Leone, L. Lorenzi: Plesso di Matematica, Dipartimento di Scienze Matema\-ti\-che, Fisiche e Informatiche, Università degli Studi di Parma, Parco Area delle Scienze 53/A, 43124 Parma, Italy}
\email{davide.addona@unipr.it, vincenzo.leone@unipr.it, luca.lorenzi@unipr.it}

\thanks{ 
The authors are members of GNAMPA of the Italian Istituto Nazionale di Alta Matematica (INdAM) and have been partially supported by the INdAM-GNAMPA 2026 project ``Operatori associati a sistemi di equazioni di Kolmogorov in spazi $L^p$'' (CUP E53C25002010001).
}
\vskip 0.5cm
\keywords{Vector-valued Schr\"odinger operators, maximal inequalities, reverse H\"older classes, analytic semigroups, domain characterization.}
 
\subjclass[2020]{
35J47, %Sec order elliptic systems
47D08, %Schrodinger operators
42B37, %Harmonic analysis and PDEs
}

\begin{abstract}
In this paper, we consider Schr\"odinger-type operators of the form $-\bm\Delta_{\bm a}+V$, where $\a\in L^2_{\rm loc}(\R^d;\R^d)$ and $V$ is a possibly nonsymmetric matrix-valued function with entries in $L^1_{\mathrm{loc}}(\R^d)$, whose quadratic form has real part bounded from below by a nonnegative function $\omega$ times the squared Euclidean norm. Assuming reverse H\"older conditions on the diagonal entries of $V$ and on $\omega$, we prove $L^p$-maximal inequalities. 
Moreover, under additional local boundedness assumptions on $\a$ and $\operatorname{div}(\a)$, we show that the domain of the generator coincides with the natural domain for the exponents covered by the maximal inequalities, including $p=1$.
For the same exponents $p>1$, we show that the semigroups are analytic.
\end{abstract}

\maketitle

\section{Introduction}

In this paper, we consider the vector-valued magnetic Schr\"odinger operator
\begin{equation}\label{eq:intro:operator}
    \pmb{\mathscr A}\uu=-\bm\Delta_{\bm a}\uu+V\uu,
    \qquad\;\,\uu\in C_c^\infty(\R^d;\C^m),
\end{equation}
where  $\a\colon\R^d\to\R^d$ is the magnetic potential, $\Delta_{\a} = -\nabla_{\a}^*\nabla_{\a}$, in the sense of distributions, with $\nabla_\a = \nabla -i\a$, $\bm\Delta_\a\bm u =(\Delta_\a u_1,\dots,\Delta_\a u_m)$  and $V\colon\R^d\to\R^{m\times m}$
is a matrix-valued electric potential with locally integrable entries. 
We are interested in proving maximal inequalities together with generation results in $L^p$-spaces and domain characterization. These problems were investigated in the absence of a magnetic field in \cite{ALLR24}, while in \cite{ALLOR26} the authors obtained maximal inequalities and estimates for the Riesz transform of both order zero and order one in the presence of a magnetic field $\a\in L^2_{\rm loc}(\R^d;\R^d)$. Both works concern
symmetric nonnegative matrix potentials under a comparability assumption on the smallest and largest eigenvalues of $V$. Our aim is to go beyond these assumptions and to deal with more general classes of second-order elliptic operators of the form \eqref{eq:intro:operator} with nonsymmetric electric potentials, whose eigenvalues can grow at different rates. This means that even in the case  $\a=\bm 0$, our results generalize those obtained in \cite{ALLR24}.

The magnetic Schr\"odinger operator has been widely investigated in the scalar case. In \cite{kato72}, the author studied domains on which the magnetic Schr\"odinger operator with smooth magnetic potential and diffusion is essentially self-adjoint, introducing the famous Kato inequality for the magnetic Laplace operator. In \cite{Simon73, Simon79_0, Simon79} the author improved the result by Kato, establishing essential self-adjointness under weaker assumptions on the magnetic potential. Further, the author proved a diamagnetic inequality for the semigroup associated with the magnetic Laplace operator in $L^2(\R^d;\C)$ and that the minimal and the maximal domain of the sesquilinear form in $L^2(\R^d;\C)$ coincide. We also refer to \cite{kato78, Simon82} for other results by the same authors in these directions. Finally, in \cite{LeiSim81}, the authors established essential self-adjointness under minimal assumptions on $\a$ and $\operatorname{div}(\a)$.

Returning to maximal inequalities, we recall that this question has attracted several authors. Indeed, these inequalities provide information on the domain of the realization of differential operators on $L^p$-spaces and can be used to obtain Riesz transform estimates. In the scalar setting, we mention the papers \cite{BenAli10,BenAli13,Shen96}, which developed $L^p$-estimates under reverse H\"older-type assumptions involving nonnegative $V$ and $\operatorname{curl}(\a)$. These works generalize the seminal papers \cite{AuscherBenAli07,Shen95}, which addressed the case without a magnetic field. 

We recall that for $ q\in(1,\infty)\cup\{\infty\}$, the reverse H\"older class $B_q$ is the set of almost everywhere positive functions $w\in L_{\rm loc}^q(\R^d)$ for which
there exists a positive constant $c$ such that 
\begin{equation}
\bigg (\frac1{|Q|}\int_Q (w(x))^qdx\bigg )^{\frac1q}\le\frac c{|Q|}\int_Qw(x)dx
\label{def-Bq}
\end{equation}
for all cubes $Q\subset\R^d$. For $q=\infty$, the left-hand side in the last condition is replaced by $\esssup_{x\in Q}w(x)$. Examples of weights in $B_q$ are nonnegative polynomials as well as the functions $x\mapsto|x|^{-\alpha}$ with $x\in\R^d$ and $\alpha\in(0,d/q)$. We mention that generalizations of these classes to matrix-valued functions appear in applications to Schr\"odinger operators; see, for instance, \cite{dallara, ID24, LPR26}. 
In this paper, we use only
scalar reverse H\"older conditions, since our proofs combine domination arguments with the estimates on the diagonal part of
the potential. Nevertheless, we show a link between our assumptions on $V$ and matrix-valued reverse H\"older conditions (see Remark \ref{rmk:vector_Bp}).

In recent years, interest in vector-valued elliptic and parabolic operators with unbounded coefficients has grown considerably due to their wide range of applications. For instance, generation results in $L^p$-spaces related to the Lebesgue measure and characterization of the domain have been proved for nonmagnetic Schr\"odinger systems with variable diffusion in \cite{ALM25,KLMR18}. The authors used a
noncommutative version of the Dore--Venni theorem due to Monniaux and Pr\"uss \cite{MP} to obtain generation on the intersection of the differential and multiplication domains. The Monniaux-Pr\"uss perturbation theorem has also been used in \cite{HLPRS} for a class of elliptic systems with a drift term.
Analytic semigroup generation
and domain characterization were further proved in \cite{ALMR21,ALMR22}. In all the previous papers, the coefficients are assumed smooth enough. Hence, the results proved in \cite{ALMR21,ALMR22,ALM25,KLMR18, KMR20} do not cover the case of potentials with singular entries, as is the case in \cite{ALLR24, ALLOR26} and in this paper.

In order to state the main results of the paper we introduce the following standing assumptions. 
\begin{hyps}\label{hyp-operatore}
\begin{enumerate}[\rm(i)] 
\item 
The magnetic potential $\a$ belongs to $L^2_{\rm loc}(\R^d;\R^d)$.
\item
The electric potential $ V\colon \R^d\to\R^{m\times m}$ is a matrix-valued function with entries $v_{ij}\in L^1_{\rm loc}(\R^d)$ for all $ i,j=1,\dots,m$. Moreover, there exists a nonnegative function $\omega\colon\R^d\to\R$ belonging to $L^1_{\rm loc}(\R^d)$ such that, for almost every $x\in\R^d$,
\begin{align*}
\langle V(x)\xi, \xi \rangle \ge \omega(x)\|\xi\|^2,\qquad\;\,\xi\in\R^m.
\end{align*}
\item 
There exists a positive constant $\kappa$ such that, for every $\xi\in \C^m$ and almost every $x\in\R^d$,
\begin{align*}
|\operatorname{Im}\langle V(x)\xi,\xi\rangle|\le  \kappa\operatorname{Re}\langle V(x)\xi,\xi\rangle.
\end{align*}
\end{enumerate}
\end{hyps}

These assumptions ensure that it is possible to define the realization $\bm A$ of $\pmb{\mathscr A}$ on $L^2(\R^d;\C^m)$ via form methods. Its opposite is the generator of a strongly continuous semigroup, denoted by $(e^{-t\bm A})_{t\ge0}$. Due to a diamagnetic inequality this semigroup is dominated by the one generated by $\Delta - \omega$ on $L^2(\R^d;\C)$ and this implies that $(e^{-t\bm A})_{t\geq0}$ extends to a strongly continuous semigroup of contractions on $L^p(\R^d;\C^m)$ for every $p\in[1,\infty)$, with infinitesimal generator $-\bm A_p$. We refer to Section \ref{sec:def} for more details.

We now state the first main result of the paper. In what follows, we set $D=\operatorname{diag}(v_{11},\dots,v_{mm})$ and $R=V-D$.

\begin{theo}\label{th:intro:m1}
Suppose that for every $\varepsilon>0$ there exists a positive constant $C_\varepsilon$ such that
\begin{equation}\label{eq:intro:coupling}
\|R(x)\xi\|\le \varepsilon\|D(x)\xi\|+ C_\varepsilon \omega(x)\|\xi\|,\qquad\;\, \xi\in\C^m,
\end{equation}
for almost every $x\in\R^d$. Then, the following assertions hold true.
\begin{enumerate}[\rm (a)]
\item There exists a positive constant $c_1$ such that
\begin{equation*}
\|\bm\Delta_{\a} \uu\|_1 + \|V\uu\|_1 \le c_1 \|\bm{A}_1 \uu\|_1,\qquad\;\,\uu\in D(\bm{A}_1).
\end{equation*}
\item If $\omega$ and $v_{jj}$ belong to $B_q$ for some $ q\in (1,\infty)\cup\{\infty\}$ and every $j=1,\dots,m$, then there exists a positive constant $c_p$ such that
\begin{equation*}
\|\bm\Delta_{\a} \uu\|_p+\|V\uu\|_p \le c_p\|\bm{A}_p \uu\|_p,\qquad\;\,\uu\in D(\bm{A}_p)
\end{equation*}
for every $p\in[1,q+\delta)$, with the convention that $q+\delta=\infty$ if $q=\infty$, and where $\delta\in(0,\infty)$ only depends on $[\omega]_{B_q}, [v_{11}]_{B_q},\dots, [v_{mm}]_{B_q}$.
\end{enumerate}
\end{theo}

We remark that, even in the symmetric case, condition \eqref{eq:intro:coupling} is less restrictive than requiring comparability between the minimal ($\lambda_V$) and maximal $(\Lambda_V)$ eigenvalues of $V$, namely $\Lambda_V\le C\lambda_V$ for some constant $C\ge 1$. Moreover, condition \eqref{eq:intro:coupling} includes the diagonal case without imposing any relation among the diagonal entries. It is worth mentioning that without a condition of this type, maximal inequalities may fail, as the counterexample in Section \ref{sec:exa} shows.

Concerning the generation results, under additional assumptions on the magnetic potential we prove the following generation result with domain characterization, which is, to the best of our knowledge, new even in the scalar case. 

\begin{theo}
\label{thm:domain_intro}
Assume that $\a\in L_{\rm loc}^\infty(\R^d;\R^d)$ and $\operatorname{div}(\a)\in L^\infty_{\mathrm{loc}}(\mathbb R^d)$. Under the assumptions of Theorem \ref{th:intro:m1}, for $p=1$
and for every $p>1$ covered by part (b) of that theorem, the set
\begin{equation}\label{eq:nat:dom}
    \{\uu\in L^p(\R^d;\C^m):\bm\Delta_\a\uu, V\uu\in L^p(\R^d;\C^m)\}.
\end{equation} 
coincides with the Kato maximal domain 
\begin{equation*}
\{\uu\in L^p(\R^d;\C^m): V\uu\in L^1_{\mathrm{loc}}(\R^d;\C^m),\ -\bm\Delta_\a \uu+V\uu\in L^p(\R^d;\C^m)\}.
\end{equation*}
In particular, the realization $-\bm{A}_p$ with domain \eqref{eq:nat:dom} generates a strongly continuous semigroup of contractions. 
\end{theo}

Theorem \ref{thm:domain_intro} and the assumptions on $\a$ ensure that $D(\bm{A}_p)$ is contained in $W^{2,p}_{\rm loc}(\R^d;\C^m)$ for $p\in(1,\infty)$ and provides additional regularity for functions in the domain of the generator. As a further property of this semigroup, we show that the semigroup is also analytic for $p\in(1,\infty)$.

\subsection{Organization of the paper}
In Section \ref{sec:def} we construct the nonsymmetric form realization of the operator $\pmb{\mathscr A}$ introduced in \eqref{eq:intro:operator} and show that the semigroup generated by $-\bm A$ extends in a consistent way to every $L^p$-space. In 
Section \ref{sec:MI} we establish the maximal inequalities by combining
scalar resolvent bounds with the decomposition $V=D+R$ and the approximation machinery. In Section \ref{sec:GR} we prove that the realization of $\bm\Delta_\a-V$ in $L^p(\R^d;\C^m)$ with maximal domain generates a $C_0$-semigroup, and by applying the results of the previous section we characterize the domain of the generator.
Finally, in Section \ref{sec:exa} we provide some examples of potentials $V$ to which the results of this paper apply. We also show that condition~\eqref{eq:intro:coupling} cannot be dropped
in general by exhibiting a system whose potential does not satisfy this condition and for which the maximal inequalities of
Theorem~\ref{th:intro:m1} fail for every $p\in[1,\infty)$.

\subsection{Notation}
Let $\K$ be either $\R$ or $\C$. For every $\xi\in\K^j$, $\|\xi\| = \langle\xi,\xi\rangle^{\frac12}$ stands for the Euclidean norm of $\xi\in\K^j$, $j\in\{d,m\}$ with $d,m\in\N$. The canonical basis of $\K^j$ is denoted by $\bm{e}_1,\dots,\bm{e}_j$.
If $\bm f\colon\R^d\to \K^m$, then $\|\bm f\|$ denotes the scalar function defined as $\|\bm f\|(x)=\|\bm f(x)\|$ for every $x\in\R^d$. Moreover, 
$\operatorname{sign}(\f) = \f\|\f\|^{-1}{\mathds 1}_{\{\f\ne \bm{0}\}}$, where, for every $\Omega\subset\R^d$, $\mathds 1_{\Omega}$ is its characteristic function. 

For $x\in \R^d$ and $r>0$, we denote by $B(x,r)$ the ball in $\R^d$ of center $x$ and radius $r$.

$C_c^{\infty}(\R^d;\mathbb{K}^m)$ denotes the space of compactly supported and infinitely differentiable functions $\f:\R^d\to\mathbb{K}^m$ and $L^p(\R^d;\mathbb{K}^m)$ denotes the space of (the equivalence classes of) measurable $\mathbb K^m$-valued functions, for which
$\|\f\|_p^p= \int_{\R^d}\|\f(x)\|^pdx$ is finite, if $p\in[1,\infty)$, and such that
$\|\f\|_{\infty}= {\rm ess\sup}_{x\in\R^d}\|\f(x)\|<\infty$, if $p=\infty$. $L^p_{\rm loc}(\R^d;\mathbb{K}^m)$ is the set of (equivalence classes of) measurable functions that belong to $L^p(\Omega;\mathbb{K}^m)$ for every bounded measurable subset $\Omega$ of $\R^d$.
For $k\in\N$ and $p$ as above, $W^{k,p}(\R^d;\mathbb{K}^m)$ denotes the Sobolev space of order $k$, i.e., the space of functions $\f\in L^p(\R^d;\mathbb{K}^m)$ such that the distributional derivative $\displaystyle\frac{\partial^{\beta}\f}{\partial x^{\beta}}$ belongs to $L^p(\R^d;\mathbb{K}^m)$ for every multi-index $\beta$ with length at most  $k$. When $p=2$, we write $H^k(\R^d;\mathbb{K}^m)$ instead of $W^{k,2}(\R^d;\mathbb{K}^m)$. If $\mathbb K=\mathbb R$ and $m=1$, in the previous spaces we omit the codomain. Moreover, we simply write $\partial_k$ instead of $\displaystyle\frac{\partial}{\partial x_k}$.

The minimum of the positive constants $c$ such that \eqref{def-Bq} is satisfied is denoted by $[w]_{B_q}$. H\"older's inequality shows that 
$B_q\subseteq B_p$ with $[w]_{B_p}\le [w]_{B_q}$ for every $p\in(1,q)$.

The space of bounded linear operators from a Banach space $X$ into another Banach space $Y$ is denoted by $\mathscr{L}(X,Y)$. If $Y=X$ we simply write $\mathscr{L}(X)$. 

If $a,b\in\R$, then $a\wedge b\coloneqq\min\{a,b\}$.

\section{Definition of the operator}\label{sec:def}
Given the potential matrix $V\colon\R^d\to \R^{m\times m}$, we define the symmetric and antisymmetric parts of $V$ by
\begin{equation*}
    V_S\coloneqq\frac{V+V^\star}{2},\qquad\;\,
    V_A\coloneqq\frac{V-V^\star}{2},
\end{equation*}
respectively.
Notice that for every $x\in\R^d$ and every $\xi\in\C^m$ one has
\begin{align*}
    \operatorname{Re}\langle V(x)\xi,\xi\rangle = \frac12\langle V(x)\xi,\xi\rangle+\frac12\overline{\langle V(x)\xi,\xi\rangle} = \frac12\langle V(x)\xi,\xi\rangle+\frac12\langle \xi,V(x)\xi\rangle = \langle V_S(x)\xi,\xi\rangle
\end{align*}
and, similarly, $\operatorname{Im}\langle V(x)\xi,\xi\rangle = \langle V_A(x)\xi,\xi\rangle$. 

\begin{rem}
\label{rem:inv:hyp:V}
Hypotheses \ref{hyp-operatore} on the matrix $V$ are invariant under conjugate transposition. This can be easily seen since $\operatorname{Re}\langle V(\cdot)\xi,\xi\rangle = \operatorname{Re}\langle (V(\cdot))^*\xi,\xi\rangle$ and $\operatorname{Im}\langle V(\cdot)\xi,\xi\rangle = - \operatorname{Im}\langle (V(\cdot))^*\xi,\xi\rangle$ for every $\xi\in\C^m$.
\end{rem}
 
In what follows, we will use the magnetic Sobolev space  
\begin{equation*}
H_{\a}^1(\R^d;\C^m)\coloneqq\{\bm{f}\in L^2(\R^d;\C^m)\colon \nabla_{\a}f_j\in L^2(\R^d;\C^d) \textit{ for } j=1,\dots,m\},
\end{equation*}
which is a Hilbert space if endowed with the norm $\|\cdot\|_{H^1_{\a}}^2\coloneqq\|\cdot\|_2^2+\|\nabla_{\a}\cdot\|_2^2$.

We now introduce the realization $\bm{A}$  of the operator $\bm{\mathcal A}$ on $L^2(\R^d;\C^m)$ via the sesquilinear form $\mathfrak{a}\colon D(\mathfrak{a})\times D(\mathfrak{a})\to\C$, defined by
\begin{equation*}
\mathfrak{a}(\bm{u},\bm{v})\coloneqq\sum_{j=1}^m\int_{\R^d}\langle \nabla_{\a} u_j(x),\nabla_{\a} v_j(x)\rangle dx+\int_{\R^d}\langle V(x) \bm{u}(x),\bm{v}(x) \rangle dx,     
\end{equation*}
for every $\bm{u},\bm{v}\in D(\mathfrak{a})$, where
$D(\mathfrak{a})\coloneqq\{\bm{f}\in H_{\a}^1(\R^d;\C^m):V_S^{\frac{1}{2}}\bm{f}\in L^2(\R^d;\C^m)\}$ 
is endowed with the natural norm $\|\bm f\|_{D(\mathfrak{a})}^2
=\|\bm f\|_2^2+\operatorname{Re}(\mathfrak{a}({\bm f},{\bm f}))$ for every $\bm f\in D(\mathfrak{a})$. 

The following proposition collects the main properties of the form $\mathfrak{a}$ that we need in the paper.

\begin{prop}\label{prop:prop:a}
The sesquilinear form $\mathfrak{a}$ is densely defined, accretive, continuous and closed. Further, $C^\infty_c(\R^d;\C^m)$ is dense in $D(\mathfrak a)$.
\end{prop}
\begin{proof}
The form $\mathfrak{a}$ is densely defined since $C_c^\infty(\R^d;\C^m)\subset D(\mathfrak{a})$, as it is immediate to check.  Moreover, Hypothesis \ref{hyp-operatore}(ii) ensures that the form is accretive. To prove the continuity of $\mathfrak{a}$, we use Hypothesis \ref{hyp-operatore}(iii) to estimate
\begin{align*}
|\operatorname{Im}\mathfrak{a}({\bm u},{\bm u})|
=\bigg |\int_{\R^d}\langle V_A\uu,\uu\rangle dx\bigg |       
\le \kappa\int_{\R^d}\langle V_S\uu,\uu\rangle dx \le \kappa\operatorname{Re}(\mathfrak{a}(\uu,\uu))
\end{align*}
for every $\uu\in D(\mathfrak{a})$. This proves that the form $\mathfrak{a}$ is sectorial, hence from \cite[Proposition 1.8] {Ouhabaz} it is continuous.

To prove that the form is closed, we fix a Cauchy sequence $(\f_n)_{n\in\N}\subset (D(\mathfrak{a}),\|\cdot\|_{D(\mathfrak{a})})$. Since $\|{\bm g}\|_{H^1_{\bm a}} \le \|{\bm g}\|_2 + \|\nabla_{\a} {\bm g}\|_{2} + \|V_S^{\frac12}{\bm g}\|_{2} = \|{\bm g}\|_{D({\mathfrak a})}$ for every ${\bm g}\in D(\mathfrak{a})$, $(\f_n)_{n\in\N}$ is a Cauchy sequence in $H_{\a}^1(\R^d;\C^m)$ and $(V_S^{\frac{1}{2}}\f_n)_{n\in\N}$ is a Cauchy sequence in $L^2(\R^d;\C^m)$. The completeness of these two spaces implies that
there exist $\f\in H_{\a}^1(\R^d;\C^m)$ and $\bm g\in L^2(\R^d;\C^m)$ such that $(\f_n)_{n\in\N}$ converges to $\f$ in $H_{\a}^1(\R^d;\C^m)$ and $(V_S^{\frac12}\f_n)_{n\in\N}$ converges to $\bm g$ in $L^2(\R^d;\C^m)$, as $n$ tends to $\infty$. By a standard argument, the uniqueness of the limit implies that $\bm g=V_S^{\frac{1}{2}}\f$. Hence, $\f\in D(\mathfrak{a})$ and $\f_n$ converges to $\f$ in $D(\mathfrak{a})$ as $n$ tends to $\infty$.

The density of $C_c^\infty(\R^d;\C^m)$ in the domain of $\mathfrak{a}$ follows as in \cite[Proposition 2.6]{ALLOR26} by replacing $V$ with its symmetric part $V_S$.
\end{proof}

In view of Proposition \ref{prop:prop:a} and \cite[Proposition 1.51 \& Theorem 1.52]{Ouhabaz}, it follows that we can associate a closed operator $\bm{A}$ with the form $\mathfrak{a}$ such that its opposite generates an analytic strongly continuous semigroup $(e^{-t\bm A})_{t\geq0}$ of contractions on $L^2(\R^d;\C^m)$.

We introduce the form $\mathfrak{h}$ associated to the scalar operator $-\Delta+\omega$ in $L^2(\R^d;\C)$, which is defined by
\begin{equation*}
\mathfrak{h}(u,v)=\int_{\R^d}\langle \D u(x),\D v(x)\rangle dx +\int_{\R^d} \omega(x) u(x)\overline{v(x)}dx,\qquad\;\, u,v\in	D(\mathfrak{h}),
\end{equation*}
where $D(\mathfrak{h})\coloneqq\{u\in H^1(\R^d;\C)\colon \sqrt{\omega}u\in L^2(\R^d;\C)\}$. We recall that $\omega$ is nonnegative and it belongs to $L^1_{\rm loc}(\R^d)$ by Hypothesis \ref{hyp-operatore}(ii). Since the form $\mathfrak{h}$ is densely defined, accretive, symmetric and closed, it is associated with a nonnegative self-adjoint operator $H$, which is a realization in $L^2(\R^d;\C)$ of $-\Delta+\omega$ and such that $-H$ generates a positive, strongly continuous analytic semigroup of contractions, which we denote by $(e^{-tH})_{t\ge0}$. It is well-known that $(e^{-tH})_{t\ge0}$ extends to a strongly continuous semigroup $(e^{-tH_p})_{t\ge0}$ on $L^p(\R^d;\C)$ for every $p\in [1,\infty)$, with infinitesimal generator $-H_p$. The semigroups are consistent, which means that
$e^{-tH_p}f=e^{-tH_q}f$ for every $t>0$, every $p,q\in [1,\infty)$ and every $f\in L^p(\R^d;\C)\cap L^q(\R^d;\C)$. Moreover, for every $f\in L^p(\R^d;\C)\cap L^2(\R^d;\C)$ and $\varepsilon>0$, $H_p(\varepsilon+H_p)^{-1}f=-\Delta (\varepsilon+H_p)^{-1}f+\omega (\varepsilon+H_p)^{-1}f\in L^p(\R^d;\C)\cap L^2(\R^d;\C)$.

The semigroup $(e^{-tH})_{t\ge 0}$ provides us with an upper bound for the vector-valued semigroup $(e^{-t\bm{A}})_{t\ge 0}$ as the following proposition shows. Its proof can be obtained arguing as in \cite[Theorem 3.1]{ALLOR26} with slight modifications. For the reader's convenience we provide a sketch of the proof.

\begin{prop}
\label{prop-2.3}
For every $\uu\in L^2(\R^d;\C^m)$ the diamagnetic inequality
\begin{equation}\label{eq:diamagnetic:ineq}
\|(e^{-t{\bm A}}\uu)(x)\|\le (e^{-tH}\|\uu\|)(x),
\end{equation}
holds true for every $t>0$ and almost every $x\in\R^d$.
\end{prop}

\begin{proof}
The proof is based on an abstract result in \cite[Theorem 2.30]{Ouhabaz}, which requires us to verify that (i) $\uu\in D(\mathfrak{a})$ implies that $\|\uu\|\in D(\mathfrak{h})$, (ii) if $\uu\in D(\mathfrak{a})$ and $f\in D(\mathfrak{h})$ is such that $|f|\le\|\uu\|$, then $\bm{g}=|f|\|\uu\|^{-1}\uu \in D(\mathfrak{a})$ and (iii)
$\operatorname{Re}\mathfrak{a}(\uu,\bm{g})\ge \mathfrak{h}(\|\uu\|,|f|)$ for every $({\uu},f)\in D(\mathfrak a)\times D(\mathfrak h)$ such that $|f|\le\|\uu\|$. 

To prove the first property, one uses the condition $\langle V_S\uu,\uu\rangle\ge \omega\|\uu\|^2$ to infer that the function $\sqrt{\omega}\|\uu\|$ belongs to $L^2(\R^d)$, so that $\|\uu\|\in D(\mathfrak{h})$ since 
$\uu\in H^1_{\bm{a}}(\R^d;\C^m)$ implies that $\|\uu\|\in H^1(\R^d)$. Property (ii) follows from an approximation argument. Indeed, the sequence $(\bm{g}_n)_{n\in\N}$ defined by
$\bm{g}_n=|f|(\|\uu\|+n^{-1})^{-1}\uu$ is contained in
$H^1_{\bm{a}}(\R^d;\C^m)$. Moreover, it converges to $\bm{g}$ in $L^2(\R^d;\C^m)$ by dominated convergence and, still by dominated convergence, the magnetic gradient of each of its components converges in $L^2(\R^d;\R^d)$. Hence, $\bm{g}\in H^1_{\bm a}(\R^d;\C^m)$. Finally, it is immediate to check that $V_S^{\frac{1}{2}}\bm{g}$ belongs to $L^2(\R^d;\C^m)$, so that $\bm{g}\in D(\mathfrak{a})$.

Finally, to prove (iii), we fix $({\uu},f)\in D(\mathfrak a)\times D(\mathfrak h)$ such that $|f|\le\|\uu\|$. A direct computation shows that 
\begin{align*}
\sum_{j=1}^m\re\langle\D_{\a} u_j,\D_{\a}g_j\rangle
& =\langle\nabla\|\uu\|,\nabla|f|\rangle 
+\frac{|f|}{\|\uu\|}\bigg( \sum_{j=1}^m\|\D_{\a} u_j\|^2-\|\D\|\uu\|\|^2\bigg)
{\mathds 1}_{\{\uu\ne \bf{0}\}}\\
& \ge \langle\nabla\|\uu\|,\nabla|f|\rangle.
\end{align*}
Since $\operatorname{Re}\langle V(x)\xi,\xi\rangle \geq \omega(x) |\xi|^2$ for every $\xi\in\C^m$, we infer
\begin{align*}
\operatorname{Re}\mathfrak{a}({\uu},\bm{g})
\ge &\int_{\R^d}\langle\nabla\|\uu\|,\nabla|f|\rangle dx
+\int_{\R^d}\frac{|f|}{\|\uu\|}\operatorname{Re}\langle V\uu,\uu\rangle {\mathds 1}_{\{\uu\ne \bf{0}\}} dx\\
\ge& \int_{\R^d}\langle\nabla\|\uu\|,\nabla|f|\rangle dx+\int_{\R^d}\omega\|\uu\||f|dx = \mathfrak{h}(\|\uu\|,|f|),
\end{align*} 
The assertion follows.
\end{proof}

\begin{prop}
\label{prop:LP_semigroups}
The semigroup $(e^{-t\bm A})_{t\geq0}$ extends to a strongly continuous semigroup of contractions on $L^p(\R^d;\C^m)$ for every $p\in[1,\infty)$, which we denote by $(e^{-t\bm A_p})_{t\geq0}$, with infinitesimal generator $-\bm A_p$. The semigroups $(e^{-t\bm{A}_p})_{t\ge 0}$ are consistent in the sense that if $\bm f\in L^p(\R^d;\C^m)\cap L^q(\R^d;\C^m)$, then $e^{-t\bm A_p}\bm f=e^{-t\bm A_q}\bm f$. In addition, $(1+\bm A)^{-1}(C^\infty_c(\R^d;\C^m))$ is a core for $\bm A_p$ for every $p\in[1,\infty)$ and $\bm A_p\bm f=-\bm\Delta_\a\bm f+V\bm f$ for every $\bm f\in(1+\bm A)^{-1}(C^\infty_c(\R^d;\C^m))$.  
\end{prop}

\begin{proof}
Estimate \eqref{eq:diamagnetic:ineq} and the  $L^\infty$-contractivity of the semigroup $(e^{-tH})_{t\geq0}$ imply that 
\begin{equation}
\|e^{-t\bm A}\uu\|_\infty \le \|e^{-tH}
\|\uu\|\|_\infty\le \|\uu\|_\infty,\qquad\;\,t>0, 
\label{diamagn-A-H}\end{equation}
for every $\uu\in L^2(\R^d;\C^m)\cap L^\infty(\R^d;\C^m)$. Hence, $(e^{-t\bm A})_{t\ge0}$ is $L^\infty$-contractive and it can be extended to a strongly continuous semigroup in $L^p(\R^d;\C^m)$ for every $p\in[2,\infty)$ by a  classical result (see, e.g., \cite[Section 2.2]{Ouhabaz}). To extend the semigroup 
to $L^p(\R^d;\C^m)$ for $p\in (1,2)$, we use a duality argument. For this purpose, we consider the adjoint form $\mathfrak{a}^*$, defined as $\mathfrak{a}^*(\bm u, \bm v) = \overline{\mathfrak{a}(\bm v, \bm u)}$ for every $\bm u, \bm v\in D(\mathfrak{a})$. This form is associated with the operator $\bm A^*$, whose opposite is the generator of the adjoint semigroup $(e^{-t\bm A^*})_{t\ge0}$, since the matrix-valued function $V^*$ satisfies Hypotheses \ref{hyp-operatore} (with the same constants as $V$) (see Remark \ref{rem:inv:hyp:V}). In particular, \eqref{diamagn-A-H} holds true with $\bm{A}$ being replaced by $\bm{A}^*$. 
The same arguments used above show that the semigroup $(e^{-t\bm{A}^*})_{t\ge 0}$ extends to $L^{p}(\R^d;\C^m)$ for every $p\in (2,\infty)$, so that $(e^{-t\bm{A}})_{t\ge 0}$
extends to a strongly continuous semigroup on $L^p(\R^d;\C^m)$ for $p\in (1,2)$.
The case $p=1$ follows as in the scalar case (see e.g., \cite[p. 56]{Ouhabaz}). Hence, $(e^{-t\bm{A}})_{t\ge 0}$ extends to the $L^p$-scale for $p\in [1,\infty)$, and, denoting these semigroups by $(e^{-t\bm{A}_p})_{t\ge 0}$ it is easy to check that they are consistent.

To prove that $(1+\bm A)^{-1}(C^\infty_c(\R^d;\C^m))$ is the core for $\bm A_p$ for every $p\in[1,\infty)$, we fix $\bm f\in D(\bm A_p)$ and let $\bm g\in L^p(\R^d;\C^m)$ such that $\bm f=(1+\bm A_p)^{-1}\bm g$.
Since $C^\infty_c(\R^d;\C^m)$ is dense in $L^p(\R^d;\C^m)$, we can determine a sequence 
$(\bm g_n)_{n\in\N}\subset C^\infty_c(\R^d;\C^m)$ which converges to $\bm g$ in $L^p(\R^d;\C^m)$. Since $(1+\bm{A}_p)^{-1}$ and $\bm{A}_p(1+\bm{A}_p)^{-1}$ belong to ${\mathscr L}(L^p(\R^d;\C^m))$ and $(1+\bm{A})^{-1}\bm{g_n}=(1+\bm{A}_p)^{-1}\bm{g_n}\in D(\bm{A})\cap D(\bm{A}_p)$ for every $n\in\N$,
$(1+\bm{A})^{-1}\bm{g}_n$ converges to 
$\f$ in $D(\bm{A}_p)$ as $n$ tends to infinity.

Finally, the representation $\bm A_p\bm f=-\bm \Delta_\a\bm f+V\bm f$ for every $\bm f\in (1+\bm A)^{-1}(C^\infty_c(\R^d;\C^m))$ follows from the definition of the form $\mathfrak a$ and the consistency of the semigroups, since for every $\bm f\in (1+\bm A)^{-1}(C^\infty_c(\R^d;\C^m))$ we get $\bm A_p\bm f=\bm A_2\bm f=-\bm \Delta_\a\bm f+V\bm f$, where $-\bm\Delta_\a\bm f$ is meant in the following distributional sense:
\begin{align*}
\langle-\bm\Delta_\a\bm f,\bm\phi\rangle
&=\sum_{j=1}^m\int_{\R^d}
  \langle\nabla_\a f_j,\nabla_\a\varphi_j\rangle dx,\qquad\;\, \bm\varphi\in C_c^\infty(\R^d;\C^m). \qedhere
\end{align*}
\end{proof}

If $V=0$, then we denote $(e^{-t\bm A_p})_{t\geq0}$ and $\bm A_p$ by $(e^{-t\bm L_p})_{t\geq0}$ and $\bm L_p$, respectively. The following result follows from classical bounded perturbation arguments.

\begin{cor}
\label{coro:ident_operatori}
Assume that $V$ is bounded. Then, for every $p\in[1,\infty)$ it holds that $\bm A_p=\bm L_p+V$, with domain $D(\bm A_p)=D(\bm L_p)$.   
\end{cor}

\section{Maximal inequalities}\label{sec:MI}

In this section, for every $x\in\R^d$ we split $V(x)=D(x)+R(x)$, where $D(x)$ is the diagonal matrix whose entries are the elements $v_{11}(x),\dots,v_{mm}(x)$ of the matrix $V(x)$. In addition to Hypotheses \ref{hyp-operatore}, we assume the following further condition.
\begin{hyp}
\label{hyp:decomposition}
For every $\varepsilon>0$ there exists a positive constant $C_\varepsilon=C_{D,\varepsilon}$ such that
\begin{equation}
\|R(x)\xi\|\le \varepsilon\|D(x)\xi\|+C_\varepsilon \omega\|\xi\|, \qquad\;\,\xi\in\C^m,
\label{eq:decomposition}
\end{equation}
for almost every $x\in\R^d$, where $\omega$ is the function introduced in Hypothesis \ref{hyp-operatore}$($ii$)$.
\end{hyp}

\begin{rem}
It is not restrictive to assume that $D$ is the diagonal part of the matrix $V$. Indeed, suppose that $V(x)=\widetilde D(x)+\widetilde R(x)$, where $\widetilde D(x)$ is a diagonal matrix, with nonnegative measurable entries $d_1(x),\ldots,d_m(x)$ such that $0\le \omega\le d_j$ on $\R^d$ for every $j=1,\dots,m$, and $\widetilde D$,
$\widetilde R$ satisfy Hypothesis \ref{hyp:decomposition} with a positive constant $\widetilde C_{\varepsilon}$. We claim that also $D$ and $R$ satisfy the same assumption. For this purpose, we observe that since  $\widetilde R(x)=R(x)+D(x)-\widetilde D(x)$, it follows from \eqref{eq:decomposition} that
\begin{align}
|v_{jj}(x)-d_j(x)|\le \|\widetilde R(x){\bm e}_j\|
\le \varepsilon d_j+\widetilde C_{\varepsilon}\omega(x)
\label{eq:rem:ipo:gen}
\end{align}
for every $x\in\R^d$, $\varepsilon>0$ and $j=1,\ldots,m$. Taking $\varepsilon=\frac{1}{2}$
 and recalling that $\omega\le v_{jj}$, we conclude that
\begin{align}
d_j(x)\le 2v_{jj}(x)+2\widetilde C_{\frac12}\omega(x)
\le 2(1+\widetilde C_{\frac12})v_{jj}(x),
\label{eq:rem:ipo:gen-1}
\end{align}
for every $x\in\R^d$ and $j=1,\dots,m$. This estimate implies that, for every $\varepsilon>0$, and $x\in\R^d$,
\begin{align*}
\|R(x)\xi\|
& \le  \|\widetilde R(x)\xi\|+\|D(x)\xi-\widetilde D(x)\xi\| \\
& \le  2\varepsilon \|\widetilde D(x)\xi\|+2\widetilde C_{\varepsilon}\omega\|\xi\|\\
& \le  4\varepsilon(1+\widetilde C_{\frac12})\|D(x)\xi\|+2\widetilde C_{\varepsilon}\omega\|\xi\|.
\end{align*}
The arbitrariness of $\varepsilon>0$ shows that the pair $D$ and $R$ also satisfy the condition \eqref{eq:decomposition}.

We also stress that $d_j\in B_p$ for some $p\in (1,\infty)$ if and only if $v_{jj}\in B_p$. Indeed, \eqref{eq:rem:ipo:gen} (with $\varepsilon=1$) implies that $v_{jj}\le (2+\widetilde C_1)d_j$. The claim follows from this inequality and 
\eqref{eq:rem:ipo:gen-1}.
\end{rem}

The main result of this section is the proof of Theorem \ref{th:intro:m1}, which is split into different steps.
First, we approximate the potential $V$ and the matrix-valued functions $D,R$ in its decomposition using bounded matrix-valued functions $V_n, D_n,R_n$, $n\in\N$, respectively. This allows us to obtain maximal inequalities in the spirit of Theorem \ref{th:intro:m1} for the approximating potentials. The key fact is that the constants which appear in the estimates of the statement are independent of $n\in\N$. Then, by means of an approximation argument, we obtain Theorem \ref{th:intro:m1} in its full generality.

For every $n\in\N$, we set $E_n\coloneqq \{x\in\R^d:\max_{i=1,\ldots,m}v_{ii}(x)\le n\}$, $\omega_n\coloneqq \omega\wedge n$, and
\begin{align*}
D_n\coloneqq\operatorname{diag}(v_{11}\wedge n,\dots,v_{mm}\wedge n),\qquad\;\,  R_n\coloneqq\mathds 1_{E_n}R, \qquad\;\,
V_n\coloneqq D_n+R_n.    
\end{align*}
\begin{lemma}
\label{lem:prop_appross}
For every $n\in\N$, the function $\omega_n$ and the matrix-valued functions $V_n$, $D_n$ and $R_n$ satisfy the same conditions in Hypotheses \ref{hyp-operatore} and \ref{hyp:decomposition} as $\omega$, $V$, $D$ and $R$, respectively, with the same constants independent of $n\in\N$.    
Further, $V_n$, $D_n$ and $R_n$ converge pointwise to $V$, $D$ and $R$, respectively,  as $n$ tends to infinity.
\end{lemma}
\begin{proof}
We notice that, for every $i=1,\ldots,m$, $v_{ii}\geq \omega$ almost everywhere in $\R^d$ by Hypothesis \ref{hyp-operatore}(ii). 

If $x\in E_n$, then $V_n(x)=V(x)$ and so $\operatorname{Re}\langle V(x)\xi,\xi\rangle \geq \omega(x)|\xi|^2=\omega_n(x)|\xi|^2$. Hence, by Hypothesis \ref{hyp-operatore}(iii), for every $\xi\in\C^m$,
\begin{align*}
|\operatorname{Im}\langle V_n(x)\xi,\xi\rangle|
= & |\operatorname{Im}\langle V(x)\xi,\xi\rangle|
\le \kappa\operatorname{Re}\langle V(x)\xi,\xi\rangle
= \kappa\operatorname{Re}\langle V_n(x)\xi,\xi\rangle.
\end{align*}

If $x\in \R^d\setminus E_n$, then $V_n=D_n$ and again we obtain $\operatorname{Re}\langle V_n(x)\xi,\xi\rangle \geq \omega_n(x)  |\xi|^2$ for every $\xi\in\C^m$. Furthermore, $\operatorname{Im}\langle V_n(x)\xi,\xi\rangle=0$ for every $\xi \in\C^m$, therefore, Hypothesis \ref{hyp-operatore}(iii) is trivially satisfied. 

It remains to verify condition \eqref{eq:decomposition}. If $x\in \R^d\setminus E_n$ then $R_n(x)=\bm{0}$ and it is obviously satisfied. If $x\in E_n$, then $R_n(x)=R(x)$ and we still get the assertion.

Finally, fix $x\in \R^d$ and notice that there exists $\overline n\in\N$ such that $x\in E_n$ for every $n\geq \overline n$. It follows that $V_n(x)=V(x)$, $D_n(x)=D(x)$ and $R_n(x)=R(x)$ for every $n\geq \overline n$. Since $D_n$ and $\omega_n$ are bounded, \eqref{eq:decomposition} implies that $R_n$ is bounded as well.
\end{proof}

For every $n\in\N$ and $p\in[1,\infty)$, we denote by $\bm A_{p,n}$ and $\bm B_{p,n}$ the infinitesimal generators obtained by means of Proposition \ref{prop:LP_semigroups} with potentials $V_n$ and $D_n$, respectively. We further denote by $(e^{-t\bm A_{p,n}})_{t\geq0}$ and $(e^{-t\bm B_{p,n}})_{t\geq0}$ the corresponding strongly continuous semigroups. 
We remark that the semigroups $(e^{-t\bm A_{p,n}})_{t\geq0}$ and $(e^{-t\bm B_{p,n}})_{t\geq0}$ are both consistent on the $L^p$-scale.
Moreover, $\bm A_{2,n}$ and $\bm B_{2,n}$ are the operators associated with the sesquilinear forms $\mathfrak{a}_n$ and $\mathfrak{b}_n$, defined, respectively, by
\begin{align*}
&\mathfrak{a}_n(\bm{u},\bm{v})=\sum_{j=1}^m\int_{\R^d}\langle \nabla_{\a} u_j(x),\nabla_{\a} v_j(x)\rangle dx+\int_{\R^d}\langle V_n(x) \bm{u}(x),\bm{v}(x) \rangle dx,\\[1mm]
&\mathfrak{b}_n(\bm{u},\bm{v})=\sum_{j=1}^m\int_{\R^d}\langle \nabla_{\a} u_j(x),\nabla_{\a} v_j(x)\rangle dx+\int_{\R^d}\langle D_n(x) \bm{u}(x),\bm{v}(x) \rangle dx 
\end{align*}
for every ${\bm u}, {\bm v}\in H^1_{\bm a}(\R^d;\C^m)$.  
Finally, for every $n\in\N$, we also consider the realization $H_{p,n}$ in $L^p(\R^d;\C)$ of the formal operator $-\Delta+\omega_n$, with domain
$D(H_{p,n})=D_p(\Delta)=W^{2,p}(\R^d;\C)$, if $p\in (1,\infty)$, and $D(H_{1,n})=D_1(\Delta)=\{u\in L^1(\R^d;\C): \Delta u\in L^1(\R^d;\C)\}$, if $p=1$. Each operator $-H_{p,n}$ generates a positive strongly continuous analytic semigroup $(e^{-tH_{p,n}})_{t\ge 0}$ on $L^p(\R^d;\C)$ and the semigroups are consistent.

\begin{cor}
\label{coro:prop_appr}
For every $n\in\N$ and every $p\in[1,\infty)$, ${\bm A}_{p,n}=\bm L_{p}+V_n$, ${\bm B}_{p,n}=\bm L_p+D_n$ and $\bm A_{p,n}=\bm B_{p,n}+R_n$, with domains $D(\bm A_{p,n})=D(\bm B_{p,n})=D(\bm L_p)$. Further, for every $t\geq0$ and every $\bm u\in L^2(\R^d;\C^m)\cap L^p(\R^d;\C^m)$,
\begin{equation}\label{eq:diam:sg:aprx}
\|(e^{-t{\bm A}_{p,n}}\bm u)(x)\|\le(e^{-tH_{p,n}}\|\bm u\|)(x), \qquad\;\, \|(e^{-t{\bm B}_{p,n}}\bm u)(x)\|\le (e^{-tH_{p,n}}\|\bm u\|)(x)
\end{equation}
for almost every $x\in\R^d$. In particular, for every $\mu>0$ and every $\bm u\in L^2(\R^d;\C^m)\cap L^p(\R^d;\C^m)$,
\begin{align}
\|(\mu+\bm A_{p,n})^{-1}\uu\|\le (\mu+H_{p,n})^{-1}\|\uu\|,\qquad\;\,
\|(\mu+\bm B_{p,n})^{-1}\bm u\| \le (\mu+H_{p,n})^{-1}\|\bm u\|
\label{stima-resolv}
\end{align}
almost everywhere in $\R^d$.
\end{cor}

\begin{proof}
The first part is a simple application of Corollary \ref{coro:ident_operatori} since $V_n$ and $D_n$ are bounded. 

To prove \eqref{eq:diam:sg:aprx}, we observe that Lemma \ref{lem:prop_appross} shows that
$\langle V_n(x)\xi,\xi\rangle \geq \omega_n(x) |\xi|^2$ and $\langle D_n(x)\xi,\xi\rangle \geq \omega_n(x) |\xi|^2$ for every $\xi\in\R^m$. 
Since the operator $H_{2,n}$ is associated with the form
$\mathfrak{h}_n:H^1(\R^d;\C)\times H^1(\R^d;\C)\to\C$, defined by 
\begin{equation*}
\mathfrak{h}_n(u,v)=\int_{\R^d}\langle \D u(x),\D v(x)\rangle dx +\int_{\R^d} \omega_n u(x)\overline{v(x)}dx,\qquad\;\,
u,v\in	H^1(\R^d;\C),
\end{equation*}
the same arguments in the proof of Proposition \ref{prop-2.3}, applied to the pairs $(\mathfrak{a}_n,\mathfrak{h}_n)$ and 
$(\mathfrak{b}_n,\mathfrak{h}_n)$ yield  \eqref{eq:diam:sg:aprx} with $p=2$. For the other values of $p$, \eqref{eq:diam:sg:aprx} follows by the consistency of the semigroups.

The estimates in \eqref{stima-resolv} follow from \eqref{eq:diam:sg:aprx}, writing the resolvent operator as the Laplace transform of the semigroup.  
\end{proof}

\begin{rem}
Since $\omega$ is nonnegative, from \eqref{eq:diamagnetic:ineq} it follows that 
\begin{equation}\label{weak-diamagnetic} 
\|e^{-t\bm{A_{p,n}}}\bm u\|\le e^{-tH}\|\bm u\|\le e^{t\Delta}\|\bm u\|,\qquad\;\, t>0,
\end{equation}
almost everywhere in $\R^d$ for every $\uu\in L^2(\R^d;\C^m)$, where $(e^{t\Delta})_{t\ge 0}$ denotes the Gauss-Weierstrass semigroup.
\end{rem}

Before stating the result for bounded matrix potentials, we recall maximal inequalities for scalar Schr\"odinger operators with truncated potentials obtained in \cite[Lemma A.3 \& Lemma A.4]{ALLOR26}. Here, for every $n\in\N$ and every nonnegative $v\in L^1_{\rm loc}(\R^d)$, the operator $T_p^n$ $(p\in [1,\infty))$ is the realization of the operator $-\Delta+v\wedge n$ in $L^p(\R^d;\C)$, with domain $D_p(\Delta)$, if $p\in (1,\infty)$, and $D_1(\Delta)$ if $p=1$.

\begin{lemma}
\label{lemma:operatori_scalari_n}
The following assertions hold.
\begin{enumerate}[\rm(i)]
\item For every $p\in[1,\infty)$, the operator $-T_p^n$ generates a positive and strongly continuous analytic semigroup $(e^{-tT_p^n})_{t\ge 0}$ in $L^p(\R^d;\C)$. The semigroups $(e^{-tT_p^n})_{t\ge 0}$ are consistent with each other.
\item  For every $u\in D_1(\Delta)$ it holds that
\begin{equation*}
\|(v\wedge n)u\|_1\le \|T_1^nu\|_1, \qquad\;\, \|\Delta u\|_1\le 2\|T_1^nu\|_1,
\end{equation*}
and, if $v\in B_q$ for some $q\in (1,\infty)\cup\{\infty\}$, then there exists a positive constant $c_p$, which depends on $[v]_{B_p}$ but is independent of $n\in\N$, such that
\begin{equation*}
\|(v\wedge n)u\|_p+\|\Delta u\|_p\le c_p\|T_p^nu\|_p , \qquad\;\, u\in D_p(\Delta),
\end{equation*}
for every $p\in [1,q]$, if $q<\infty$, and for every $p\in [1,\infty)$, if $q=\infty$. 
\end{enumerate}
\end{lemma}

As a byproduct, we obtain the following.
\begin{cor}
\label{coro:max_ineq_diag}    
Let $D=\operatorname{diag}(d_1,\ldots,d_m)$ be a diagonal matrix-valued function such that $d_i\in L^1_{\rm loc}(\R^d)$ is nonnegative for every $i=1,\ldots,m$ and, for every $n\in\N$, set $D_n\coloneqq\operatorname{diag}(d_1\wedge n,\ldots,d_m\wedge n)$. Then,
\begin{enumerate}[\rm (i)]
\item 
for every $\bm u\in (D_1(\Delta))^m$ it holds that
\begin{align*}
\|D_n\bm u\|_1\le \sqrt m\|(\bm \Delta-D_n)\bm u\|_1, \qquad\;\, \|\bm \Delta \bm u\|_1\le 2\sqrt m\|(\bm \Delta-D_n)\bm u\|_1;     
\end{align*}
\item 
if $d_i\in B_q$ for some $q\in(1,\infty)\cup\{\infty\}$ and every $i=1,\ldots,m$, then there exists a positive constant $c_p$, which depends on $[d_1]_{B_p}, \ldots,[d_m]_{B_p}$ but is independent of $n$, such that 
\begin{align*}
\|D_n\bm u\|_p+\|\bm \Delta\bm u\|_p\le c_p\|(\bm \Delta-D_n)\bm u\|_p, \qquad\;\, \bm u\in (D_p(\Delta))^m,    
\end{align*}
for every $p\in[1,q]$ if $q<\infty$, and every $p\in[1,\infty)$ if $q=\infty$.
\end{enumerate}
\end{cor}

\begin{theo}
\label{thm:dis_max_bounded}
Let Hypotheses \ref{hyp-operatore} and \ref{hyp:decomposition} hold. Then, there exists a positive constant $\tilde c_1$, independent of $n$, such that
\begin{align*}
\|\bm\Delta_\a\bm f\|_1+\|V_n\bm f\|_1\le \tilde c_1\|{\bm A}_{1,n}{\bm f}\|_1, \qquad \bm f\in D(\bm A_{1,n})=D(\bm L_1), \qquad\;\, n\in\N.    
\end{align*}
If further $\omega, v_{11},\ldots,v_{mm}\in B_q$ for some $q\in(1,\infty)\cup\{\infty\}$, then, there exists a positive constant $\tilde c_p$, independent of $n\in\N$, such that
\begin{align*}
\|\bm \Delta_\a\bm f\|_p+\|V_n\bm f\|_p\le \tilde c_p\|\bm A_{p,n}\bm f\|_p, \qquad\;\, \bm f\in D(\bm A_{p,n})=D(\bm L_{p}), \;\, n\in\N,
\end{align*}
for every $p\in[1,q+\delta)$ $($with the convention that $q+\delta=\infty$ if $q=\infty)$, where $\delta$ depends on $[\omega]_{B_q}, [v_{11}]_{B_q},\ldots, [v_{mm}]_{B_q}$ but is independent of $n\in\N$. 
\end{theo}
\begin{proof}
Throughout the proof, $K_p$ denotes a positive constant which is independent of $n$ and the functions that we consider, and may vary from line to line.

Fix $\mu>0$. First, we consider the case $\omega,v_{11},\ldots,v_{mm}\in B_q$ for some $q\in(1,\infty)\cup\{\infty\}$. By the self-improvement of the reverse H\"older class (see \cite{gehring}) there exist positive constants $\delta_\omega,\delta_1,\dots,\delta_m$ such that $\omega\in B_{q+\delta_\omega}$ and $v_{ii}\in B_{q+\delta_i}$ for every $i=1,\dots,m$. We set $\delta\coloneqq\min\{\delta_\omega,\delta_1,\ldots,\delta_m\}$ and consider $p\in[1,q+\delta)$.

Fix $\bm u\in C^\infty_c(\R^d;\C^m)$ and set ${\bm h}=(\mu+\bm A_{p,n})^{-1}\bm u$ and $\bm v= (\mu+\bm B_{p,n})^{-1}\bm u$.
From Corollary \ref{coro:prop_appr} and Lemma \ref{lemma:operatori_scalari_n}, it follows that
\begin{align}
\|\omega_n{\bm h}\|_p
\le & \|\omega_n(\mu+H_{p,n})^{-1}\|\bm u\|\|_p\notag\\
\le &K_p\|(-\Delta+\omega_n)(\mu+H_{p,n})^{-1}\|\bm u\|\|_p\notag\\
\le & K_p(\|\uu\|_p+\|\mu(\mu+H_{p,n})^{-1}\|\bm u\|\|_p)\le 2K_p\|\uu\|_p
\label{eq:est:w_n}
\end{align}
and, analogously, $\|\omega_n\bm v\|_p\le K_p\|\bm u\|_p$. Further, we notice that ${\bm h}=(\mu+\bm B_{p,n})^{-1}(\bm u-R_n{\bm h})$, since $\mu{\bm h}+\bm B_{p,n}{\bm h}+R_n{\bm h}=\mu{\bm h}+\bm A_{p,n}{\bm h}=\bm u$. From Corollaries \ref{coro:prop_appr} and \ref{coro:max_ineq_diag}, it follows that
\begin{align}
\|D_n{\bm h}\|_p= \|D_n(\mu+\bm B_{p,n})^{-1}(\bm u-R_n{\bm h})\|_p\le K_p\|\bm u-R_n{\bm h}\|_p
\le K_p\|\bm u\|_p+K_p\|R_n{\bm h}\|_p.
\label{brigadiere}
\end{align}

Thanks to Lemma \ref{lem:prop_appross}, we can apply Hypothesis \ref{hyp:decomposition}
with $\varepsilon=(2K_p)^{-1}$ (where $K_p$ is the constant on the last side of \eqref{brigadiere}) to the matrix-valued functions $D_n$ and $R_n$. Using also \eqref{eq:est:w_n}, we obtain that
\begin{equation}
\label{eq:est:Rn}
K_p\|R_n{\bm h}\|_p\le \frac{1}{2}\|D_n{\bm h}\|_p+K_pC_\varepsilon\|\omega_n{\bm h}\|_p\le \frac{1}{2}\|D_n{\bm h}\|_p+K_p\|\bm u\|_p.
\end{equation}
From \eqref{brigadiere} and \eqref{eq:est:Rn} we conclude that
$\|D_n{\bm h}\|_p\le K_p\|\bm u\|_p$. 
This estimate, together with Lemma \ref{lem:prop_appross} and \eqref{eq:est:w_n}, allows us to conclude that
\begin{align}
\label{disuguaglianza_finale_1}
\|V_n{\bm h}\|_p\le \|D_n{\bm h}\|_p+\|R_n{\bm h}\|_p\le 2\|D_n{\bm h}\|_p+K_p\|\omega_n{\bm h}\|_p\le K_p\|\bm u\|_p.    
\end{align}

By density, \eqref{disuguaglianza_finale_1} can be extended to every $\bm u\in L^p(\R^d;\C^m)$ with ${\bm h}=(\mu+\bm A_{p,n})^{-1}\bm u$ or, equivalently,
$\|V_n\bm u\|_p\le K_p\|\bm A_{p,n}\uu+\mu\bm u\|_p$ for every $\bm u\in D(\bm L_p)$.    
Letting $\mu$ tend to $0$ gives 
\begin{align*}
\|V_n\bm u\|_p\le c_p\|\bm A_{p,n}\bm u\|_p, \qquad\;\, \bm u\in D(\bm L_p).    
\end{align*}

To conclude, we notice that, from Proposition \ref{prop:LP_semigroups}, it follows that
$\bm \Delta_\a(1+\bm A_{p,n})^{-1}\bm f=(-\bm A_{p,n}+V_n)(1+\bm A_{p,n})^{-1}\bm f$ for every 
$\bm f\in C^\infty_c(\R^d;\C^m)$ and then
\begin{align*}
\|\bm \Delta_\a(1+\bm A_{p,n})^{-1}\bm f\|_p &\le\|\bm A_{p,n}(1+\bm A_{p,n})^{-1}\bm f\|_p+\|V_n(1+\bm A_{p,n})^{-1}\bm f\|_p\\
&\le  K_p\|\bm A_{p,n}(1+\bm A_{p,n})^{-1}\bm f\|_p.     
\end{align*}
The density of $(1+\bm A_{p,n})^{-1}(C^\infty_c(\R^d;\C^m))$ in $D(\bm L_p)$ (see again Proposition \ref{prop:LP_semigroups}) yields the assertion.

The case $p=1$ can be treated in the same way, since Corollary \ref{coro:max_ineq_diag} gives the maximal inequality under the only assumption $\omega,v_{11},\ldots,v_{mm}\in L^1_{\rm loc}(\R^d)$. 
\end{proof}

To prove maximal inequalities for unbounded potentials $V$, we need the following approximation result.

\begin{prop}
\label{prop:conv_risolventi}
For every $\bm u\in C^\infty_c(\R^d;\C^m)$, the sequence $((1+\bm A_{p,n})^{-1}\bm u)_{n\in\N}$ converges to $(1+\bm A_{p})^{-1}\bm u$ in $L^p(\R^d;\C^m)$ as $n$ tends to $\infty$, for every $p\in [1,\infty)$.    
\end{prop}
\begin{proof}
Fix $\bm u\in C^\infty_c(\R^d;\C^m)$ and set $\bm f_n= (1+\bm A_{p,n})^{-1}\bm u$ for every $n\in\N$. From \eqref{weak-diamagnetic} and the representation of the resolvent as the Laplace transform of the semigroup, it follows that 
\begin{align}
\label{controllo_f_n}
\|\bm f_n\|\le (1-\Delta)^{-1}\|\bm u\|\in L^p(\R^d), \qquad\;\, p\in[1,\infty)\cup\{\infty\},\;\, n\in\N.
\end{align}
For every $n\in\N$, the consistency of the semigroups $(e^{-t\bm A_{p,n}})_{t\ge0}$ (for $p\in[1,\infty)$) gives  
\begin{align}
\|\bm f_n\|_2^2
&\le \|\bm f_n\|_2^2+\operatorname{Re}\mathfrak a_n(\bm f_n,\bm f_n)
 =\operatorname{Re}\langle (1+\bm A_{2,n})\bm f_n,\bm f_n\rangle_{L^2(\R^d;\C^m)}\notag\\
&=\operatorname{Re}\langle\bm u,\bm f_n\rangle_{L^2(\R^d;\C^m)}
 \leq\|\bm u\|_2\|\bm f_n\|_2.
\label{stima_norma_forma_n}
\end{align}
This implies that $\|\bm f_n\|_2\le \|\bm u\|_2$ for every $n\in\N$ and, consequently, $\|\nabla_\a\bm f_n\|_2\le \|\bm u\|_2$ for every $n\in\N$, which means that $(\bm f_n)_{n\in\N}$ is a bounded sequence in $H^1_\a(\R^d;\C^m)$. It follows that, up to a subsequence, $(\bm f_n)_{n\in\N}$ weakly converges in $H^1_\a(\R^d;\C^m)$ to a function $\bm f$. 

Since $\nabla \bm f_n=\nabla_\a\bm f_n+i\a\bm f_n$ and $\|\bm f_n\|_\infty\le \|\bm u\|_\infty$ by \eqref{controllo_f_n}, for every $n\in\N$, we infer that $(\bm f_n)_{n\in\N}$ is a bounded sequence in $W^{1,2}(B;\C^m)$ for every ball $B$ of  $\R^d$. By the Rellich-Kondrachov theorem (\cite[Section 5.7]{evans}) and a diagonal argument, it follows that there exists a subsequence $(\bm f_{n_k})_{k\in\N}$ that converges in $L^2_{\rm loc}(\R^d;\C^m)$ and almost everywhere in $\R^d$ to a function $\bm g\in L^2_{\rm loc}(\R^d;\C^m)$. By the uniqueness of the limit, we deduce that $\bm g=\bm f$.
Moreover, from \eqref{controllo_f_n} and the dominated convergence theorem, we infer that $\bm f_{n_k}$ converges to $\bm f$ in $L^p(\R^d;\C^m)$ as $k$ tends to $\infty$ for every $p\in[1,\infty)$. 

It remains to identify the limit $\bm f$. Up to passing to a subsequence, we can assume that $\bm f_{n_k}$ weakly converges to $\bm f$ in $H^1_\a(\R^d;\C^m)$. The pointwise convergence of $V_n$ to $V$ by Lemma \ref{lem:prop_appross}, the $L^2$-convergence of $\f_{n_k}$ to $\bm f$ and Fatou's lemma applied to \eqref{stima_norma_forma_n} imply that 
\begin{align*}
\|\bm f\|_2^2+\|\nabla_\a\bm f\|_2^2+\int_{\R^d}\operatorname{Re}\langle V\bm f,\bm f\rangle dx\le \|\bm u\|_2\liminf_{k\to\infty}\|\bm f_{n_k}\|_{2}\le\|\bm u\|_2^2.     
\end{align*}
This implies that $\bm f\in D(\mathfrak a)$ since $\operatorname{Re}\langle V\xi,\xi\rangle=\langle V_S\xi,\xi\rangle$ for every $\xi\in \C^m$. Furthermore, since the operator $1+\bm A_{2,n}$ is associated with the form $1+\mathfrak{a}_n$ for every $n\in\N$, it follows that
\begin{align}
(1+\mathfrak{a}_{n_k})(\f_{n_k},\bm\varphi) 
=& \int_{\R^d}\langle \bm f_{n_k},\bm \varphi\rangle dx+\sum_{j=1}^m\int_{\R^d}\langle \nabla_\a (f_{n_k})_j,\nabla_\a\varphi_j\rangle dx+\int_{\R^d}\langle V_{n_k}\bm f_{n_k},\bm \varphi\rangle dx\notag\\
=&\int_{\R^d}\langle\f_{n_k}+\bm{A}_{2,n_k}\f_{n_k},\bm\varphi\rangle dx
=\int_{\R^d}\langle \bm u,\bm \varphi\rangle dx 
\label{forma_n}    
\end{align}
for every $\bm\varphi\in C^\infty_c(\R^d;\C^m)$. Notice that $(V_{n_k}\bm f_{n_k})_{k\in\N}$ converges in $L^1(B;\C^m)$ to $V\bm f$ for every bounded measurable $B\subseteq \R^d$ by the dominated convergence theorem, since $V_{n_k}\bm f_{n_k}$ converges pointwise to $V\bm f$ and
$\|V_{n_k}\bm f_{n_k}\|\le \|V_{n_k}\|\|\f_{n_k}\|\le \|\bm u\|_\infty \|V\|$, which belongs to $L^1_{\rm loc}(\R^d)$,
since the entries of $V$ belong to $L^1_{\rm loc}(\R^d)$.
Letting $k$ tend to infinity in \eqref{forma_n} and recalling that $\bm \varphi$ has compact support, we infer that
\begin{align*}
(1+\mathfrak{a})(\bm f,\bm \varphi) = 
\int_{\R^d}\langle \bm f,\bm \varphi\rangle dx+\sum_{j=1}^m\int_{\R^d}\langle \nabla_\a f_j,\nabla_\a\varphi_j\rangle dx+\int_{\R^d}\langle V\bm f,\bm \varphi\rangle dx=\int_{\R^d}\langle \bm u,\bm \varphi\rangle dx
\end{align*}
for every $\bm \varphi\in C^\infty_c(\R^d;\C^m)$.

The density of $C^\infty_c(\R^d;\C^m)$ in $D(\mathfrak a)$ (see Proposition \ref{prop:prop:a}) implies that $\bm f\in D(\bm A_2)$ and $(1+\bm A_2)\bm f=\bm u$, i.e., $\bm f=(1+\bm A_2)^{-1}\bm u$. 
By consistency of the resolvents, $\bm f=(1+\bm A_2)^{-1}\bm u=(1+\bm A_p)^{-1}\bm u$.

The same argument applies to every subsequence of $(\bm f_n)_{n\in\N}$, which therefore has a further subsequence converging in $L^p(\R^d;\C^m)$ to
$(1+\bm A_p)^{-1}\bm u$. Hence the whole sequence converges to this limit.
\end{proof}

Now we are in position to prove Theorem \ref{th:intro:m1} in its full generality.

\begin{proof}[Proof of Theorem \ref{th:intro:m1}]
Fix $p\in[1,\infty)$ and $\bm u\in C^\infty_c(\R^d;\C^m)$. Set $\bm f=(1+\bm A_p)^{-1}\bm u$ and let $\bm f_n=(1+\bm A_{p,n})^{-1}\bm u$ for every $n\in\N$. From Theorem \ref{thm:dis_max_bounded} we know that, for every $n\in\N$,
\begin{align}
\label{stima_appr_finale}
\|V_n\bm f_n\|_p+\|\bm \Delta_\a\bm f_n\|_p\le C_p\|\bm A_{p,n}\bm f_n\|_p,
\end{align}
where $C_p$ is a positive constant independent of $n$. Since $\bm A_{p,n}\f_n = (\bm L_p+V_n)\bm f_n=\bm u-\bm f_n$ for every $n\in\N$, by Proposition \ref{prop:conv_risolventi} the sequence $(\bm A_{p,n}\bm f_n)_{n\in\N}$ converges to $\bm u-\bm f=\bm A_p\bm f$ in $L^p(\R^d;\C^m)$. The same proposition and the pointwise convergence of $V_n$ to $V$ allow us to pass to a subsequence and apply Fatou's lemma in \eqref{stima_appr_finale} to obtain
\begin{align}
\label{fatou1}
\|V\bm f\|_p\le\liminf_{k\to\infty}\|V_{n_k}\bm f_{n_k}\|_p\le C_p\liminf_{k\to \infty}\|\bm A_{p,n_k}\bm f_{n_k}\|_p = C_p\|\bm A_p\bm f\|_p.   
\end{align}
Further, from Proposition \ref{prop:LP_semigroups}, $\bm A_p\bm f=-\bm \Delta_\a\bm f+V\bm f$. Hence, $\Delta_\a\bm f\in L^p(\R^d;\C^m)$ and, from \eqref{fatou1}, 
\begin{equation*}
\|\bm \Delta_\a\bm f\|_p\le \|V\bm f\|_p+\|\bm A_p\bm f\|_p\le (1+C_p)\|\bm A_p\bm f\|_p.
\end{equation*}
The density of $(1+\bm A_p)^{-1}(C^\infty_c(\R^d;\C^m))$ in $D(\bm A_p)$, proved in Proposition \ref{prop:LP_semigroups}, completes the proof.
Indeed, fix $u\in D(\bm{A}_p)$ and a sequence $(\bm{u}_n)\subset (1+\bm A_p)^{-1}(C^\infty_c(\R^d;\C^m))$ converging to $\uu$ in $D(\bm{A}_p)$. Since
\begin{equation*}
\|\bm\Delta_{\a} \uu_n-\bm\Delta_{\a} \uu_m\|_p+\|V\uu_n-V\uu_m\|_p \le (1+2C_p)\|\bm{A}_p \uu_n-\bm{A}_p \uu_m\|_p
\end{equation*}
for every $m,n\in\N$, we conclude that 
$(V\uu_n)_{n\in\N}$ and $(\bm\Delta_{\a} \uu_n)_{n\in\N}$
 are Cauchy sequences in $L^p(\R^d;\C^m)$. Hence, they converge to some functions
$\bm{v}_1$ and $\bm{v}_2$ in $L^p(\R^d;\C^m)$. Clearly, 
$\bm{v}_1=\bm\Delta_{\a} \uu$ and $\bm v_2=V\uu$ since $\uu_n$ converges to $\uu$ in $L^p(\R^d;\C^m)$ and, hence, almost everywhere on $\R^d$, up to a subsequence.
Since $\bm{\Delta}_{\a}\uu_n=-\bm{A}_p\uu_n+V\uu_n$ for every $n\in\N$, we now conclude that $\bm{\Delta}_{\a}\uu_n$ converges in $L^p(\R^d;\C^m)$ to $-\bm{A}_p\uu+V\uu=
\bm{\Delta}_{\a}\uu$, as $n$ tends to $\infty$.

Letting $n$ tend to $\infty$ in the estimate
\begin{equation*}
\|\bm\Delta_{\a} \uu_n\|_p+\|V\uu_n-V\uu_m\|_p \le (1+2C_p)\|\bm{A}_p \uu_n\|_p
\end{equation*}
we conclude the proof.
\end{proof}

\begin{rem}
\label{rmk:vector_Bp}
Under the condition 
$\langle V(x)\xi, \xi \rangle \ge 0$ for every $\xi\in\R^m$ and almost every $x\in\R^d$,
the assumption $v_{11},\ldots,v_{mm}\in B_p$ is verified in particular if for every cube $Q\subset\R^d$, $V$ satisfies the following two conditions:
\begin{equation}\label{eq:Bp_cond}
\bigg (\frac{1}{|Q|}\int_Q\langle V(x)\xi,\xi\rangle^p dx\bigg )^{\frac1p}\le \frac{C_V}{|Q|}\int_Q\langle V(x)\xi,\xi\rangle dx, \qquad\;\,\xi\in\R^m, 
\end{equation}
for some positive constant $C_V$, independent of $Q$ and $\xi$, and
\begin{equation}
\label{Ainfinito_cond}
\bigg |\bigg \{x\in Q:V(x)\geq \frac{\delta}{|Q|}\int_QV(y)dy\bigg\}\bigg |\geq \gamma |Q|.  
\end{equation}
for some constants $\delta>0$ and $\gamma\in (0,1)$, where the inequality in \eqref{Ainfinito_cond} has to be understood in the sense of quadratic forms. Conditions \eqref{eq:Bp_cond} and \eqref{Ainfinito_cond} have been introduced in \cite{ID24} and \cite{dallara}, respectively, for symmetric and nonnegative potentials $V$.

Taking $\xi={\bm e}_j$ ($j=1,\dots,m$) in \eqref{eq:Bp_cond}, it follows easily that the diagonal entries of $V$ belong to the reverse H\"older class $B_p$.  

Combining the previous two conditions it can be proved that also $\omega$, with the choice $\omega(x)=\min\{\langle V(x)\xi,\xi\rangle:\xi\in \R^m, \|\xi\|=1\}$ for every $x\in\R^d$, belongs to
$B_p$. Indeed, fix a cube $Q\subset\R^d$, $x\in S$ (the set in the left-hand side of \eqref{Ainfinito_cond}) and $\xi_x\in\R^m$ with $\|\xi_x\|=1$ such that $\omega(x)=\langle V(x)\xi_x,\xi_x\rangle$. Then, it follows that
\begin{align*}
|\omega(x)|^p=\langle V(x)\xi_x,\xi_x\rangle^p
&\ge  \bigg (\frac{\delta}{|Q|}\int_Q\langle V(y)\xi_x,\xi_x\rangle  dy \bigg )^p 
\ge\frac{\delta^p}{C_V^p}\frac{1}{|Q|}\int_Q\langle V(y)\xi_x,\xi_x\rangle^p dy \\
&\ge  \frac{\delta^p}{C_V^p}\frac{1}{|Q|}\int_Q|\omega(y)|^pdy.
\end{align*}
Taking the $p$th root and integrating over $S$, we obtain
\begin{align*}
\frac{1}{|Q|}\int_Q\omega(x)dx
\geq \frac{1}{|Q|}\int_S\omega(x)dx
\geq \frac{\gamma\delta}{C_V}
\bigg(\frac{1}{|Q|}\int_Q(\omega(y))^pdy\bigg)^{\frac1p}.
\end{align*}
This proves that $\omega\in B_p$.
\end{rem}

\section{Generation results}\label{sec:GR}

In this section, we show that the realization of $\bm{\Delta}_\a - V$ with maximal domain generates a strongly continuous semigroup on $L^p(\R^d;\C^m)$ for $p\in[1,\infty)$ by following the approach of Kato (see \cite{kato86}) in the scalar case without magnetic fields. Thanks to Theorem \ref{th:intro:m1} proved in the previous section, the maximal domain will coincide with the natural domain. In order to give a meaning to $\bm{\Delta}_\a$ as a distribution, the following additional conditions on the magnetic field $\a$ are necessary.  

\begin{hyp}
\label{hyp:magnetic_potential}
The magnetic potential $\a$ belongs to $L^\infty_{\rm loc}(\R^d;\R^d)$ and its distributional divergence $\operatorname{div}(\a)$ belongs to $L^\infty_{\rm loc}(\R^d)$.    
\end{hyp}

Hypotheses \ref{hyp:decomposition} and \ref{hyp:magnetic_potential} are assumed throughout the section, even when not explicitly mentioned. 

\begin{lemma}\label{lem:grad:L1}
If $u\in L^1_{\rm loc}(\R^d;\C)$ and $\Delta_\a u\in L^1_{\rm loc}(\R^d;\C)$, then $u\in W^{1,p}_{\rm loc}(\R^d;\C)$ for every $p\in\big[1,\frac{d}{d-1}\big)$, where $\frac{1}{0}\coloneqq\infty$. 
\end{lemma}

\begin{proof}
We begin by considering the case $d>1$.
Let $u$ be as in the statement and recall that Hypothesis \ref{hyp:magnetic_potential} ensures that $\Delta_\a u=\Delta u-2i\operatorname{div}(\a u)+i\operatorname{div}(\a) u-\|\a\|^2u$ in the sense of distributions. Fix $\vartheta\in C^\infty_c(\R^d)$ and set $v=\vartheta u$. Then $\Delta v=-u\Delta \vartheta +2\operatorname{div}(u\nabla \vartheta)+\vartheta \Delta u$ in the sense of distributions and this implies that
\begin{align*}
v-\Delta v
& =  \vartheta u+u\Delta\vartheta -\vartheta \Delta_\a u +i\operatorname{div}(\a) \vartheta u-\|\a\|^2\vartheta u-2\operatorname{div}(u\nabla \vartheta)-2i\operatorname{div}(\a u)\vartheta \\
& =  \vartheta u+u\Delta\vartheta -\vartheta \Delta_\a u +i\operatorname{div}(\a) \vartheta u-\|\a\|^2\vartheta u+2i u\langle \a,\nabla \vartheta\rangle-\operatorname{div}(2u(\nabla \vartheta+i\a\vartheta)) \\
&= f+\operatorname{div}(\bm g)
\end{align*}
in the sense of distributions, where 
\begin{align*}
f &\coloneqq  \vartheta u+u\Delta\vartheta -\vartheta \Delta_\a u +i\operatorname{div}(\a) \vartheta u-\|\a\|^2\vartheta u+2i u\langle \a,\nabla \vartheta\rangle\in L^1(\R^d;\C),\\
{\bm g}&\coloneqq-2u(\nabla \vartheta+i\vartheta\a)\in L^1(\R^d;\C^d).
\end{align*}
This means that for every $\varphi\in C_c^\infty(\R^d)$ one has
\begin{equation}\label{eq:v:distr}
\int_{\R^d}v(1-\Delta)\varphi\,dx = \int_{\R^d}f\varphi\,dx - \int_{\R^d}\langle \bm g,\nabla\varphi\rangle dx. 
\end{equation}
By a standard density argument, it is possible to extend \eqref{eq:v:distr} to every $\varphi\in{\mathcal S}(\R^d)$ (the Schwartz space of rapidly decreasing smooth functions).  Since $1-\Delta$ is an isomorphism on $\mathcal S (\R^d)$ we obtain 
\begin{align*}
\int_{\R^d}v\psi\,dx &
= \int_{\R^d}f(1-\Delta)^{-1}\psi\,dx - \int_{\R^d}\langle{\bm g},\nabla(1-\Delta)^{-1}\psi\rangle dx \\
&=\int_{\R^d}((1-\Delta)^{-1}f)\psi\,dx - \int_{\R^d}\langle{\bm g}, (1-\Delta)^{-1}\nabla\psi\rangle dx\\
&=\int_{\R^d}((1-\Delta)^{-1}f)\psi\,dx - \int_{\R^d}\langle(1-\Delta)^{-1}{\bm g},\nabla\psi\rangle dx,
\end{align*}
for every $\psi\in\mathcal S (\R^d)$, where in the second equality we have used the fact that the gradient and the resolvent of the Laplace operator commute. We thus infer that $v = (1-\Delta)^{-1}f + \operatorname{div}((1-\Delta)^{-1}{\bm g})$ in the sense of distributions, with $f\in L^1(\R^d;\C)$ and $\bm g\in L^1(\R^d;\C^d)$. Since both $(1-\Delta)^{-1}f$ and $(1-\Delta)^{-1}g_j$, for $j=1,\dots,d$, are in $D_1(\Delta)$, \cite[Theorem 5.7]{tanabe:1997} (applied with $m=2$, $\alpha=1$ and $\beta=0$) implies that they belong to $W^{1,p}(\R^d;\C)$ for $p\in\big[1,\frac{d}{d-1}\big)$. As a consequence, $v\in L^p(\R^d;\C)$ and thus $u\in L_{\rm loc}^p(\R^d;\C)$ for every $p\in\big[1,\frac{d}{d-1}\big)$. 

Having established that $u\in L^p_{\rm loc}(\R^d;\C)$ for all $p\in\big[1,\frac{d}{d-1}\big)$, Hypothesis \ref{hyp:magnetic_potential} ensures that $\bm g\in L^p(\R^d;\C^d)$ for the same range of exponents. 
By the Calder\'on--Zygmund theory, it follows that $(1-\Delta)^{-1}\bm g\in W^{2,p}(\R^d;\C^d)$ and, hence, $\operatorname{div}((1-\Delta)^{-1}\bm g)=(1-\Delta)^{-1}(\operatorname{div}\bm g)\in W^{1,p}(\R^d;\C)$ for every $p\in\big(1,\frac{d}{d-1}\big)$. 
 Combining this with $(1-\Delta)^{-1}f\in W^{1,p}(\R^d;\C)$, we obtain $v\in W^{1,p}(\R^d;\C)$ for every $p\in\big(1,\frac{d}{d-1}\big)$. Since $\vartheta\in C^\infty_c(\R^d)$ is arbitrary, we conclude that $u\in W^{1,p}_{\rm loc}(\R^d;\C)$ for every $p\in\big[1,\frac{d}{d-1}\big)$.

The case $d=1$ is easier since $(u'-2iau)'=\Delta_a u-ia'u+a^2u\in L^1_{\rm loc}(\R;\C)$, which implies that $u'-2iau$ is locally bounded. Since
$au\in L^1_{\rm loc}(\R;\C)$, by difference we deduce that $u\in W^{1,1}_{\rm loc}(\R;\C)$ so that $u$ is locally bounded and, again by difference, also $u'$ is bounded. We have so proved that $u\in W^{1,\infty}_{\rm loc}(\R;\C)$.
\end{proof}

\begin{rem}\label{rem:loc:rec}
The same arguments as in the proof of Lemma \ref{lem:grad:L1} show that, if $u\in L^p(\R^d;\C)$ and $\Delta_\a u\in L^p(\R^d;\C)$ for some $p\in (1,\infty)$, then $u\in W_{\rm loc}^{2,p}(\R^d;\C)$.
\end{rem}

We now prove the magnetic Kato distributional inequality for vector-valued functions. We mention that, in the scalar case, this inequality goes back to \cite[Lemma A]{kato72}, where the author considered a magnetic operator in divergence form and the stronger regularity condition $\a\in C^1(\R^d; \R^d)$. In the absence of a magnetic field it was proved in \cite[Lemma 5.1]{ALLR24}. 

\begin{lemma}
\label{lem:magn:kato}
For every $\uu\in L^1_{\rm loc}(\R^d;\C^m)$ with $\bm\Delta_{\a}\uu\in L^1_{\rm loc}(\R^d;\C^m)$ it holds that
\begin{equation*}
\Delta \|\uu\|\ge\chi_{\uu\ne\bm0}\|\uu\|^{-1}\operatorname{Re}{\langle\bm\Delta_{\bm a}\uu,\uu\rangle}    
\end{equation*}
in the sense of distributions.
\end{lemma}

\begin{proof}
    Let us begin by assuming $\uu \in C^2(\R^d; \C^m)$. For $\varepsilon > 0$, we introduce the function 
    $u_\varepsilon=(\varepsilon^2 + \|\uu\|^2)^{\frac12}$.    
For every $j=1, \dots, d$, explicit computations give
\begin{align*}
|2u_\varepsilon \partial_j u_\varepsilon| 
&=\bigg |\sum_{k=1}^m (\overline{u_k}\partial_j u_k  + u_k \partial_j \overline{u_k})\bigg |
= \bigg |\sum_{k=1}^m \big ( \overline{u_k} (\partial_j - i a_j) u_k  + u_k \overline{(\partial_j - i a_j) u_k}\big )\bigg |\\
&= |\langle (\partial_j - i a_j)\uu,\uu\rangle + \langle \uu,(\partial_j - i a_j)\uu\rangle|
\le 2 \|(\partial_j - i a_j)\uu\|\|\uu\|.
\end{align*}
It follows that
\begin{align}
\label{eq:diamag:eps}
\sum_{j=1}^d(\partial_ju_\varepsilon)^2\le u_{\varepsilon}^{-2}\|\uu\|^2\sum_{j=1}^d\|(\partial_j - i a_j)\uu\|^2\le \sum_{j=1}^d\|(\partial_j - i a_j)\uu\|^2.     
\end{align}
Moreover, taking the usual $j$-partial derivative in the expression  $2u_\varepsilon \partial_j u_\varepsilon=\sum_{k=1}^m (\overline{u_k}\partial_j u_k  + u_k \partial_j \overline{u_k})$
we obtain
\begin{align*}
2 (\partial_j u_\varepsilon)^2 + 2 u_\varepsilon \partial_j^2u_\varepsilon 
&= \sum_{k=1}^m (\overline{u_k}\partial_j^2 u_k  + u_k \partial_j^2 \overline{u_k} + 2 |\partial_j u_k|^2).
\end{align*}
Summing over $j=1,\dots,d$ we get
\begin{align*}
2 \sum_{j=1}^d(\partial_j u_\varepsilon)^2 + 2 u_\varepsilon \Delta u_\varepsilon
&=2\sum_{k=1}^m(\operatorname{Re}(\overline{u_k}\Delta u_k) +  \|\nabla u_k\|^2).
\end{align*}
Taking now into account the expression of the magnetic Laplace operator, we note that $\Delta u_k = \Delta_\a u_k + 2i \langle\a,\nabla u_k\rangle + i\operatorname{div}(\a) u_k + \|\a\|^2 u_k$. This implies that
\begin{align*}
\operatorname{Re}(\overline{u_k}\Delta u_k) + \|\nabla u_k\|^2 
&= \operatorname{Re}(\overline{u_k}\Delta_\a u_k) + \|\nabla u_k\|^2+ 2\operatorname{Re}(i \overline{u_k}\langle\a,\nabla u_k\rangle) + \|\a\|^2 |u_k|^2\\
&= \operatorname{Re}(\overline{u_k}\Delta_\a u_k) + \|\nabla_\a u_k\|^2.
\end{align*}
Hence, we have proved that
\begin{align*}
\sum_{j=1}^d(\partial_j u_\varepsilon)^2 +  u_\varepsilon \Delta u_\varepsilon  
= \operatorname{Re}\langle\bm\Delta_\a \uu,\uu\rangle+\sum_{j=1}^d \|(\partial_j - i a_j)\uu\|^2.
\end{align*}
Finally, from \eqref{eq:diamag:eps} we conclude
\begin{equation*}
\Delta u_\varepsilon = (u_\varepsilon)^{-1}\operatorname{Re}\langle\bm\Delta_{\a}\uu,\uu\rangle +  (u_\varepsilon)^{-1}\sum_{j=1}^d\left(\|(\partial_j - i a_j)\uu\|^2-(\partial_ju_\varepsilon)^2\right)\ge u_\varepsilon^{-1}\operatorname{Re}\langle\bm\Delta_{\a}\uu,\uu\rangle.
\end{equation*}

Fix now $\uu\in L^1_{\rm loc}(\R^d;\C^m)$ such that $\bm\Delta_{\bm a}\uu\in L^1_{\rm loc}(\R^d;\C^m)$.
We consider a family $(\rho_\theta)_{\theta>0}$ of mollifiers  and we set $\uu^\theta\coloneqq(u_1*\rho_\theta,\dots,u_m*\rho_\theta)$, and $u^\theta_\varepsilon\coloneqq(\|\uu^\theta\|^2+\varepsilon^2)^{\frac{1}{2}}$ for every $\varepsilon,\theta>0$. 

Since $\uu^\theta$ converges to $\uu$ in $L^1_{\rm loc}(\R^d;\C^m)$ as $\theta$ tends to $0$ and
$|u^\theta_\varepsilon-u_\varepsilon|\le |\|\uu^\theta\|-\|\uu\||
\le \|\uu^\theta-\uu\|$ for every $\varepsilon,\theta>0$,
it follows that $u^\theta_\varepsilon$ converges to $u_\varepsilon$ in $L^1_{\rm loc}(\R^d)$. Hence, $\Delta u^\theta_\varepsilon$ converges to $\Delta u_\varepsilon$ in $\mathcal D'$. Further,
\begin{align}
&(u^\theta_\varepsilon)^{-1}\operatorname{Re}\langle\bm\Delta_{\a}\uu^\theta,\uu^\theta\rangle - u_\varepsilon^{-1}\operatorname{Re}\langle\bm\Delta_{\a}\uu,\uu\rangle\notag\\ 
=\, &  (u^\theta_\varepsilon)^{-1}\operatorname{Re}\langle \bm\Delta_{\a}\uu^\theta-\bm\Delta_\a\uu,\uu^\theta\rangle + \operatorname{Re}\langle \bm\Delta_\a\uu,(u^\theta_\varepsilon)^{-1}\uu^\theta-u_\varepsilon^{-1}\uu\rangle
\label{stanco}
\end{align}
for every $\varepsilon,\theta>0$. Let us prove that the right-hand side of the previous formula vanishes as $\theta$ tends to $0$. For this purpose, we begin by observing that $\bm\Delta_\a\uu^\theta$ converges to $\bm\Delta_\a\uu$ in $L^1_{\rm loc}(\R^d;\C^m)$ as $\theta$ tends to zero. Indeed, 
\begin{equation*}
\Delta_\a u_j = \Delta u_j - 2i\langle\a,\nabla u_j\rangle -i\operatorname{div}(\a)u_j - \|\a\|^2u_j,\qquad\;\, j=1,\dots,m.
\end{equation*}
Moreover, Lemma \ref{lem:grad:L1} shows that $\nabla u_j$ belongs to $L^1_{\rm loc}(\R^d;\C^d)$ and, by assumption both $u_j$ and $\Delta_\a u_j$ belong to $L^1_{\rm loc}(\R^d;\C)$. Hence, the distributional Laplace operator $\Delta u_j$ is actually an element of $L^1_{\rm loc}(\R^d;\C)$. This implies that 
\begin{align*}
\Delta_\a u^\theta_j - \Delta_\a u_j 
 = (\Delta u_j)^\theta - \Delta u_j - 2i\langle \a,(\nabla u_j)^\theta - \nabla u_j\rangle - (i\operatorname{div}(\a)+\|\a\|^2)(u^\theta_j - u_j)
\end{align*}
for every $j=1,\ldots,m$.
Taking into account Hypothesis \ref{hyp:magnetic_potential}, from this formula the convergence in $L^1_{\rm loc}(\R^d;\C^m)$ 
of $\bm\Delta_\a\uu^\theta$ to $\bm\Delta_\a\uu$ follows.
Since $\|(u^\theta_\varepsilon)^{-1}\uu^\theta\|\le 1$, the first term on the right-hand side of \eqref{stanco} converges to $0$ in $L^1_{\rm loc}(\R^d)$

The second term in the right-hand side of \eqref{stanco} converges to zero in $L^1_{\rm loc}(\R^d)$ by dominated convergence, since 
$|\operatorname{Re}\langle \bm\Delta_\a\uu,(u^\theta_\varepsilon)^{-1}\uu^\theta-u_\varepsilon^{-1}\uu\rangle|\le 2\|\bm\Delta_\a\uu\|\in L^1_{\rm loc}(\R^d)$ and $(u^\theta_\varepsilon)^{-1}\uu^\theta-u_\varepsilon^{-1}\uu$ pointwise vanishes, as $\theta$ tends to $0$. 

Hence, we get $\Delta u_\varepsilon\ge(u_\varepsilon)^{-1}\operatorname{Re}\langle \bm\Delta_\a\uu,\uu\rangle$ for every $\uu\in L^1_{\rm loc}(\R^d;\C^m)$ with $\bm\Delta_\a\uu\in L^1_{\rm loc}(\R^d;\C^m)$.

To conclude the proof, it suffices to take the limit as $\varepsilon$ tends to $0$ in the previous distributional inequality. Indeed, $u_\varepsilon$ monotonically converges to $\|\uu\|$,  $\|u_\varepsilon^{-1}\uu\|\le 1$ on $\R^d$ and  $u_{\varepsilon}^{-1}\uu$ pointwise tends to $\chi_{\{\uu\neq\bm{0}\}}\|\uu\|^{-1}\uu$ as $\varepsilon$ vanishes. 
\end{proof}

We now introduce the set $\textup{X}\coloneqq L^1(\R^d;\C^m)+L^\infty(\R^d;\C^m)$. 
We endow this space with the natural norm
\begin{align*}
	\|\f\|_\textup{X}\coloneqq\inf\{\|\f_1\|_{1}+\|\f_2\|_{\infty}:\f=\f_1+\f_2\in \textup{X},\, \f_1\in L^1(\R^d;\C^m),\,\f_2\in L^{\infty}(\R^d;\C^m)  \}.
\end{align*}

\begin{rem}\label{rem:X:imb:L1loc}
Clearly  $L^p(\R^d;\C^m)\subset \textup{X}$ for every $p\in  [1,\infty)\cup\{\infty\}$ and, if $\f\in L^p(\R^d;\C^m)$, then $\|\f\|\in L^1(\R^d)+L^\infty(\R^d)$.

Moreover, for every measurable set $\Omega\subset\R^d$ of finite measure, the restriction map from $\textup{X}$ to $L^1(\Omega;\C^m)$ is continuous. More precisely,
\end{rem}

For further use, we need to introduce the realizations $\bm{\mathcal T}$ and $\bm{\mathcal T}_*$ of the operators $-\bm{\Delta}_\a+V$ and $-\bm{\Delta}_\a+V^*$ in $\textup{X}$, with Kato maximal domain. They are defined by
\begin{align*}
D(\bm{\mathcal T}) & =\{\f\in \textup{X}:V\f\in L^1_{\rm loc}(\R^d;\C^m),\ (-\bm{\Delta}_\a+V)\f\in \textup{X}\}, \\
\bm{\mathcal T}\f  &= (-\bm{\Delta}_\a+V)\f, \qquad\;\, \f\in D(\bm{\mathcal T})
\end{align*}
and
\begin{align*}
D(\bm{\mathcal T}_*) &= \{\f\in \textup{X}:V^*\f\in L^1_{\rm loc}(\R^d;\C^m),\ (-\bm{\Delta}_\a+V^*)\f\in \textup{X}\}, \\
\bm{\mathcal T}_*\f  &= (-\bm{\Delta}_\a+V^*)\f, \qquad\;\, \f\in D(\bm{\mathcal T}^*).
\end{align*}

Since $L^p(\R^d;\C^m)\subset \textup{X}$ for every $p\in[1,\infty)\cup\{\infty\}$, the realization of $-\bm\Delta_\a+V$ in $L^p(\R^d;\C^m)$ is the part of $\bm{\mathcal T}$ in $L^p(\R^d;\C^m)$, i.e., the operator $\bm{\mathcal T}_p$ defined by 
\begin{align*}
D(\bm{\mathcal T}_p) &=\{\f\in L^p(\R^d;\C^m):V\f\in L^1_{\rm loc}(\R^d;\C^m),\ (-\bm{\Delta}_\a+V)\f\in L^p(\R^d;\C^m)\},\\
\bm{\mathcal T}_p\f &=(-\bm{\Delta}_\a+V)\f, \qquad \f\in D(\bm{\mathcal T}_p).    
\end{align*}

The first main result of this section is the following theorem. To prove it, we need several preliminary lemmas. 

\begin{theo}\label{thm:-T_p:diss}
The operator $-\bm{\mathcal T}_p$ is $m$-dissipative for every $p\in[1,\infty)\cup\{\infty\}$.    
\end{theo}

\begin{lemma}\label{lem:step1}
For every $\mu>0$, the operators $\mu+\bm{\mathcal T}$ and $\mu+\bm{\mathcal T}_*$ are injective. Moreover, for $p\in[1,\infty)\cup\{\infty\}$, if $\uu\in D(\bm{\mathcal T})$ and $(\mu+\bm{\mathcal T})\uu\in L^p(\R^d;\C^m)$, then $\uu$ belongs to $L^p(\R^d;\C^m)$ and
\begin{equation}\label{eq:Tp:diss}
\mu\|\uu\|_p\le \|(\mu+\bm{\mathcal T})\uu\|_p.  
\end{equation}
\end{lemma}

\begin{proof}
We limit ourselves to dealing with the operator $\bm{\mathcal T}$ since the same arguments can be applied to the operator $\bm{\mathcal T}_*$, taking Remark \ref{rem:inv:hyp:V} into account.

We begin by noticing that $\uu\in L^1_{\rm loc}(\R^d;\C^m)$ and ${\bm\Delta}_\a\uu\in L^1_{\rm loc}(\R^d;\C^m)$ for every $\uu\in D(\bm{\mathcal T})$. Therefore, the diamagnetic Kato inequality proved in Lemma \ref{lem:magn:kato} together with the assumption $\omega\|\xi\|^2\le\operatorname{Re}\langle V\xi,\xi\rangle$ on $\R^d$ for every $\xi\in\C^m$, implies that
\begin{equation}\label{eq:cons:Kato}
(\mu-\Delta+\omega)\|\uu\|\le \chi_{\{\uu\neq \bm{0}\}}\|\uu\|^{-1}\operatorname{Re}\langle (\mu-\bm{\Delta}_\a+V)\uu,\uu\rangle\le \|\mu\uu+\bm{\mathcal T}\uu\|,
\end{equation}
in the sense of distributions, for every $\uu\in D(\bm{\mathcal T})$ and $\mu>0$.

As a consequence, since $\omega\ge0$ almost everywhere in $\R^d$ it follows that
\begin{equation}\label{eq:ine:distr}
\int_{\R^d}\|\uu\| (\mu\varphi-\Delta\varphi) dx\le\int_{\R^d}\|\mu\uu+\bm{\mathcal T}\uu\|\varphi dx 
\end{equation}
for every nonnegative function $\varphi\in C^{\infty}_c(\R^d)$.

Fix now a nonnegative function $\varphi\in {\mathcal S}(\R^d)$ 
and, for every $n\in\N$, let $\varphi_n=\varphi\psi(n^{-1}\cdot)$, where $\psi$ is a nonnegative cut-off function which is equal to one in a neighborhood of the origin of $\R^d$. As it is easily seen,
$\varphi_n$ converges to $\varphi$ in ${\mathcal S}(\R^d)$ as $n$ tends to $\infty$. 
Writing \eqref{eq:ine:distr}, with $\varphi_n$ replacing $\varphi$, we get 
\begin{equation}\label{eq:ine:distr:n} 
\int_{\R^d}
\|\uu\| (\mu\varphi_n-\Delta\varphi_n) dx\le\int_{\R^d}\|\mu\uu+\bm{\mathcal T}\uu\|\varphi_n dx.
\end{equation}
Since $\|\uu\|$ belongs to $L^1(\R^d)+L^{\infty}(\R^d)$, there exist $h_1\in L^1(\R^d)$  and $h_2\in L^\infty(\R^d)$ such that $\|\uu\| = h_1+h_2$ and we  have 
\begin{align*}
\bigg |\int_{\R^d}
\|\uu\| (\mu-\Delta)(\varphi_n-\varphi) dx\bigg |
\le & \|h_1\|_{L^1(\R^d)} \|(\mu-\Delta)(\varphi_n-\varphi)\|_{L^\infty(\R^d)}\\
&+  \|h_2\|_{L^\infty(\R^d)} \|(\mu-\Delta)(\varphi_n-\varphi)\|_{L^1(\R^d)}.
\end{align*}
The convergence of $(\varphi_n)_{n\in\N}$ to $\varphi$ in $\mathcal{S}(\R^d)$ and basic properties of the Schwartz space imply that both norms $ \|(\mu-\Delta)(\varphi_n-\varphi)\|_{L^\infty(\R^d)}$ and  $\|(\mu-\Delta)(\varphi_n-\varphi)\|_{L^1(\R^d)}$ converge to $0$ as $n$ tends to $\infty$. Since also  $\|\mu\uu+\bm{\mathcal T}\uu\|$ belongs to $L^1(\R^d)+L^{\infty}(\R^d)$, we can apply the same argument to the right hand side of \eqref{eq:ine:distr:n} and obtain that
\begin{equation}\label{eq:ine:distr:S}
\int_{\R^d}\|\uu\| (\mu\varphi-\Delta\varphi) dx\le\int_{\R^d}\|\mu\uu+\bm{\mathcal T}\uu\|\varphi dx 
\end{equation}
for every nonnegative $\varphi\in\mathcal{S}(\R^d)$.

Since the operator $\mu-\Delta$ is an isomorphism on ${\mathcal S}(\R^d)$ such that its inverse preserves  positivity, \eqref{eq:ine:distr:S} yields
\begin{equation}
\int_{\R^d}
\|\uu\|\varphi dx\le\int_{\R^d}\|\mu\uu+\bm{\mathcal T}\uu\|(\mu-\Delta)^{-1}\varphi dx
\label{eq:ine:distr:2}
\end{equation}
for every nonnegative $\varphi\in {\mathcal S}(\R^d)$. In particular, if $\mu\uu+\bm{\mathcal T}\uu=\bm{0}$, then $\|\uu\|=0$ almost everywhere in $\R^d$, so that $\mu+\bm{\mathcal T}$ is one-to-one.

Now, suppose that $\mu\uu+\bm{\mathcal T}\uu\in L^p(\R^d;\C^m)$ for some $p\in[1,\infty)\cup\{\infty\}$. Then, the tempered distribution $(\mu-\Delta)^{-1}\|\mu\uu+\bm{\mathcal T}\uu\|$ is actually an element of $L^p(\R^d)$. Moreover, 
$\|(\mu-\Delta)^{-1}\|_{{\mathscr L}(L^p(\R^d))}\le\mu^{-1}$, so that, from \eqref{eq:ine:distr:2} and the symmetry of the kernel of $(\mu-\Delta)^{-1}$ it follows that 
$\|\uu\|\le (\mu-\Delta)^{-1}\|\mu\uu+\bm{\mathcal T}\uu\|$ almost everywhere in $\R^d$ and, consequently, taking the $L^p$-norms, $\|\uu\|_p\le\mu^{-1}\|\mu\uu+\bm{\mathcal T}\uu\|_p$.
\end{proof}

\begin{lemma}\label{lem:step2}
For every $p\in[1,\infty)\cup\{\infty\}$ and every $\mu>0$ the operators $\bm{\mathcal T}$ and $\bm{\mathcal T}_p$ are closed and $\mu+\bm{\mathcal T}_p$ has closed range.
\end{lemma}

\begin{proof}
Let $(\uu_n)_{n\in\N}\subset D(\bm{\mathcal T})$ be such that $\uu_n$ and $\bm{\mathcal T}\uu_n$ converge, respectively, to $\uu$ and $\f$ in $\textup{X}$. From \eqref{eq:cons:Kato} (where we let $\mu$ tend to zero) we deduce that
\begin{equation}\label{eq:est:w}
\int_{\R^d}\omega\|\uu_n-\uu_m\|\varphi dx\le \int_{\R^d}\|\bm{\mathcal T}\uu_n-\bm{\mathcal T}\uu_m\|\varphi dx+\int_{\R^d}\|\uu_n-\uu_m\||\Delta\varphi|dx   
\end{equation}
for $m,n\in\N, $ and for every nonnegative function $\varphi\in C^{\infty}_c(\R^d)$.

Recalling Hypothesis \ref{hyp:decomposition}, we now prove that  $(V\uu_n\varphi)_{n\in\N}$ is a Cauchy sequence in $L^1(\R^d;\C^m)$. In fact,
\begin{align}
\int_{\R^d}\|V (\uu_n-\uu_m)\|\varphi dx
&\le \int_{\R^d}  \|D(\uu_n-\uu_m)\|\varphi dx + \int_{\R^d}   \|R(\uu_n-\uu_m)\|\varphi dx\notag\\
&\le (1+\eps)\int_{\R^d}\|D(\uu_n-\uu_m)\|\varphi dx + C_\eps \int_{\R^d}\omega   \|(\uu_n-\uu_m)\|\varphi dx.\label{eq:est:V}
\end{align}

We first verify that the integral involving $D$ is finite. Hypothesis \ref{hyp-operatore}(ii) implies that $\omega\|\uu_n-\uu_m\|\leq\|V(\uu_n-\uu_m)\|$
almost everywhere in $\R^d$. Since $D=V-R$, using  Hypothesis~\ref{hyp:decomposition}
with $\varepsilon=\frac{1}{2}$, a straightforward computation shows that
$\|D(\uu_n-\uu_m)\|\leq 2(1+C_{1/2})\|V(\uu_n-\uu_m)\|$.
The right-hand side is locally integrable because
$\uu_n,\uu_m\in D(\bm{\mathcal T})$. Thus, the integral of
$\|D(\uu_n-\uu_m)\|\varphi$ is finite for every
$\varphi\in C_c^\infty(\R^d)$.

At this point, by applying Lemma \ref{lem:magn:kato} with $m=1$, it follows that, for every nonnegative function $\varphi\in C^{\infty}_c(\R^d)$,    
\begin{align*}
\int_{\R^d}v_{jj}|(\uu_n-\uu_m)_j|\varphi dx&\le \int_{\R^d}|(-\Delta_\a  + v_{jj})(\uu_n-\uu_m)_j|\varphi dx+\int_{\R^d}|(\uu_n-\uu_m)_j|\Delta\varphi dx\\
& \le\int_{\R^d}\|(-\bm{\Delta}_\a  + D)(\uu_n-\uu_m)\|\varphi dx+\int_{\R^d}\|\uu_n-\uu_m\||\Delta\varphi| dx\\
& \le\int_{\R^d}\|(\bm{\mathcal T}-R)(\uu_n-\uu_m)\|\varphi dx+\int_{\R^d}\|\uu_n-\uu_m\||\Delta\varphi| dx
\end{align*}
for every $j=1,\dots,m$. By using again Hypothesis \ref{hyp:decomposition}, we estimate
\begin{align*}
&\int_{\R^d} \|D(\uu_n-\uu_m)\|\varphi dx\\
\le & C\int_{\R^d}(\|\bm{\mathcal T}(\uu_n-\uu_m)\|\varphi+\eps\|D(\uu_n-\uu_m)\|\varphi
+  C_\eps \omega\|\uu_n-\uu_m\|\varphi+ \|\uu_n-\uu_m\||\Delta\varphi|)dx
\end{align*}
and, choosing $\eps<(2C)^{-1}$, we obtain that
\begin{equation}
\label{eq:est:D}
\int_{\R^d} \|D(\uu_n-\uu_m)\|\varphi dx  \le 2C\int_{\R^d}(\|\bm{\mathcal T}\uu_n-\bm{\mathcal T}\uu_m\|\varphi+\omega\|\uu_n-\uu_m\|\varphi+ \|\uu_n-\uu_m\||\Delta\varphi|)dx.
\end{equation}
Combining \eqref{eq:est:V} (with $\eps=1$) and \eqref{eq:est:D}, it follows that
\begin{equation*}
\int_{\R^d} \|V(\uu_n-\uu_m)\|\varphi\,dx  \le C\int_{\R^d}(\|\bm{\mathcal T}\uu_n-\bm{\mathcal T}\uu_m\|\varphi+\omega\|\uu_n-\uu_m\|\varphi+ \|\uu_n-\uu_m\||\Delta\varphi|)dx.
\end{equation*}
Finally, taking into account \eqref{eq:est:w} we conclude that
\begin{equation*}
0\le\int_{\R^d} \|V(\uu_n-\uu_m)\|\varphi\,dx  \le C\int_{\R^d}(\|\bm{\mathcal T}\uu_n-\bm{\mathcal T}\uu_m\|\varphi+ \|\uu_n-\uu_m\||\Delta\varphi|)dx.
\end{equation*}

Since $(\bm{\mathcal T}\uu_n)_{n\in\N}$ and $(\uu_n)_{n\in\N}$ both converge in $\textup{X}$, from Remark \ref{rem:X:imb:L1loc} it follows that they converge in $L^1_{\rm loc}(\R^d;\C^m)$ and this implies that $(V\uu_n\varphi)_{n\in\N}$ is a Cauchy sequence in $L^1(\R^d;\C^m)$.
    
Moreover, up to a subsequence, we can assume that $(\uu_n)_{n\in\N}$ converges to $\uu$ almost everywhere in $\R^d$. As a consequence, $(V\uu_n)_{n\in\N}$ converges almost everywhere to $V\uu$, so that $(V\uu_n\varphi)_{n\in\N}$ converges to $V\uu\varphi$ in $L^1(\R^d;\C^m)$. The arbitrariness of $\varphi\in C^\infty_c(\R^d)$ implies that $V\uu\in L^1_{\rm loc}(\R^d;\C^m)$ and thus $(V\uu_n)_{n\in\N}$ converges to $V\uu$ in $L^1_{\rm loc}(\R^d;\C^m)$.
    	
Since $-\Delta_\a (\uu_n)_j=(\bm{\mathcal T}\uu_n)_j - (V\uu_n)_j$ for every $n\in\N$ and every $j=1,\dots,m$,  $-\Delta_\a (\uu_n)_j$  converges to $(\bm{\mathcal T}\uu)_j - (V\uu)_j$ in the sense of distributions. Moreover, the assumptions on $\a$ ensure that $-\Delta_\a (\uu_n)_j$ converges to $-\Delta_\a u_j$ in the sense of distributions for every $j=1,\dots,m$. We have so proved that $-\bm{\Delta}_\a\uu + V\uu=\f\in \textup{X}$, i.e., $\uu\in D(\bm{\mathcal T})$ and $\bm{\mathcal T}\uu=\f$.

The same arguments can be applied to show that also the operator $\bm{\mathcal T}_p$ is closed in $L^p(\R^d;\C^m)$ for every $p\in [1,\infty)\cup\{\infty\}$.
	
Finally, the closedness of the range of $\mu+\bm{\mathcal T}_p$ is a consequence of inequality \eqref{eq:Tp:diss} in Lemma \ref{lem:step1} and the closedness of the operator $\bm{\mathcal T}_p$. In fact, let $(\uu_n)_{n\in\N}$ be a sequence in $(\mu+\bm{\mathcal T}_p)(D(\bm{\mathcal T}_p))$ converging to some function $\uu$ in $L^p(\R^d;\C^m)$ as $n$ tends to $\infty$. Then, for all $n\in\N$, there exists ${\bm v}_n\in D(\bm{\mathcal T}_p)$ such that $(\mu+\bm{\mathcal T}_p){\bm v}_n = \uu_n $. From \eqref{eq:Tp:diss}, it follows that
\begin{equation*}
\mu\| {\bm v}_n - {\bm v}_m\|_p \le \|(\mu+\bm{\mathcal T}_p)({\bm v}_n-{\bm v}_m)\|_p = \|\uu_n - \uu_m\|_p. 
\end{equation*}
This implies that $({\bm v}_n)_{n\in\N}$ is a Cauchy sequence in $L^p(\R^d;\C^m)$ and then it converges to some function $\bm v$ in $L^p(\R^d;\C^m)$ as $n$ tends to $\infty$.
	
As a consequence, $\bm{\mathcal T}_p{\bm v}_n = \uu_n - \mu{\bm v}_n$ converges to $\uu-\mu{\bm v}$ in $L^p(\R^d;\C^m)$ and since $\bm{\mathcal T}_p$ is closed, we conclude that ${\bm v}\in D(\bm{\mathcal T}_p)$ and $\bm{\mathcal T}_p{\bm v}=\uu-\mu{\bm v}$. This is equivalent to saying that $\uu\in (\mu+\bm{\mathcal T}_p)(D(\bm{\mathcal T}_p))$ and the proof is now complete.
\end{proof}

We can now prove Theorem \ref{thm:-T_p:diss}.

\begin{proof}[Proof of Theorem \ref{thm:-T_p:diss}]
Throughout the proof, $\mu$ is a positive constant, arbitrarily fixed.

From Lemma \ref{lem:step1}, we already know that
$-\bm{\mathcal T}_p$ is dissipative and $\mu+\bm{\mathcal T}_p$ is injective. Hence, we just need to prove that the operators $\mu+\bm{\mathcal T}$ and $\mu+\bm{\mathcal T}_p$ are surjective. Once this is proved the estimate $\|(\mu+\bm{\mathcal T}_p)^{-1}\uu\|_p\le \mu^{-1}\|\uu\|_p$ for every $\uu\in L^p(\R^d;\C^m)$ will follow from Lemma \ref{lem:step1}.
	
The main steps to prove this property are the cases $p=1$ and $p=\infty$. Once the surjectivity of the operators $\mu+\bm{\mathcal T}_1$ and $\mu+\bm{\mathcal T}_{\infty}$ is proved, the other cases follow easily.
	
From Lemma \ref{lem:step2}, we know that $\mu+\bm{\mathcal T}_1$ has closed range. Hence, it remains to prove that $\mu+\bm{\mathcal T}_1$ has dense range. Assume that 
\begin{equation*}
0=\int_{\R^d}\langle \bm{v},(\mu+\bm{\mathcal T}_1)\uu\rangle dx=\int_{\R^d}\langle \bm{v},(\mu-\bm \Delta_\a+V)\uu\rangle dx, \qquad\;\, \uu\in D(\bm{\mathcal T}_1),
\end{equation*}
for some $\bm{v}\in L^\infty(\R^d;\C^m)$. Since $C^{\infty}_c(\R^d;\C^m)\subset D(\bm{\mathcal T}_1)$ and $V^*\bm{v}\in L^1_{\rm loc}(\R^d;\C^m)$,
from the previous formula we infer that $(\mu-\bm{\Delta}_\a+V^*)\bm{v}=\bm{0}$ in the sense of distributions. This implies that $\bm{v}\in D(\bm{\mathcal T}_*)$ and $(\mu+\bm{\mathcal{T}}_*)\bm{v}=\bm{0}$. The injectivity of $\mu+\bm{\mathcal{T_*}}$ proved in Lemma \ref{lem:step1} yields $\bm{v}=\bm{0}$. We have so proved that the operator $\mu+\bm{\mathcal T}_1$ is invertible.
	
We now address the case $p=\infty$. For this purpose, we fix $\f\in L^\infty(\R^d;\C^m)$ and choose a  sequence $(\f_n)_{n\in\N}\subseteq L^\infty_c(\R^d;\C^m)$ which  converges pointwise to $\f$ almost everywhere in $\R^d$ and satisfies $\sup_{n\in\N}\|\bm f_n\|_\infty\le \|\bm f\|_\infty$.  
For every $n\in\N$, let $\uu_n=(\mu+\bm{\mathcal T}_1)^{-1}\f_n$.
Since $\f_n\in L^\infty(\R^d;\C^m)$, Lemma~\ref{lem:step1}
implies that $\uu_n\in L^\infty(\R^d;\C^m)$ and
\begin{align*}
\|\uu_n\|_\infty &\leq \mu^{-1}\|\f_n\|_\infty
\leq \mu^{-1}\|\f\|_\infty.
\end{align*}
Thus $\uu_n\in D(\bm{\mathcal T}_\infty)$ and
$(\mu+\bm{\mathcal T}_\infty)\uu_n=\f_n$.

Since $(\uu_n)_{n\in\N}$ is bounded in $L^\infty(\R^d;\C^m)=(L^1(\R^d;\C^m))^*$, up to a subsequence we can assume that it weakly$^*$ converges to a function $\uu \in L^\infty(\R^d;\C^m)$. This implies that
\begin{align*}
\int_{\R^d}\langle\f,\bm{\varphi}\rangle dx=&
\lim_{n\to \infty}\int_{\R^d}\langle\f_n,\bm{\varphi}\rangle dx\\
=&\lim_{n\to \infty}\int_{\R^d}\langle \uu_n,(\mu-\bm{\Delta}_\a+V^*)\bm{\varphi}\rangle dx\\
= & \int_{\R^d}\langle \uu,(\mu-\bm{\Delta}_\a+V^*)\bm{\varphi}\rangle dx
\end{align*}
for every $\bm{\varphi}\in C^\infty_c(\R^d;\C^m)$, where the first equality follows from the dominated convergence theorem and the last one from the weak$^*$-convergence of $\bm u_n$ to $\bm u$ since $(\mu-\bm \Delta_\a+V^*)\bm\varphi\in L^1(\R^d;\C^m)$ from Hypothesis \ref{hyp:magnetic_potential}. This implies that $\bm f=(\mu-\bm \Delta_\a+V)\bm u$ in the sense of distributions, i.e., $-\bm\Delta_\a\bm u+V\bm u=\bm f-\mu\bm u\in L^\infty(\R^d;\C^m)$. 
Since $\uu\in L^\infty(\R^d;\C^m)$ and the entries of $V$ are locally integrable, it follows that $V\uu\in L^1_{\rm loc}(\R^d;\C^m)$.
We have thus proved that $\bm u\in D(\bm{\mathcal T}_\infty)$, i.e., $\mu+\bm{\mathcal T}_{\infty}$ is invertible.
	
Since $\mu+\bm{\mathcal T}_1$ and $\mu+\bm{\mathcal T}_{\infty}$ are invertible, we can now easily show that also the operators $\mu+\bm{\mathcal T}$ and $\mu+\bm{\mathcal T}_p$ ($p\in (1,\infty)$) are invertible. We begin by considering the operator $\bm{\mathcal T}$. Fix $\f\in \textup{X}$ and let $\f_1\in L^1(\R^d;\C^m)$ and $\f_2\in L^\infty(\R^d;\C^m)$ be such that $\f=\f_1+\f_2$. From the above results, it follows that there exist $\uu_1\in D(\bm{\mathcal T}_1)$ and $\uu_2\in D(\bm{\mathcal T}_\infty)$ such that $(\mu+\bm{\mathcal T}_1)\uu_1=\f_1$ and $(\mu+\bm{\mathcal T}_\infty)\uu_2=\f_2$. Clearly, the function $\uu=\uu_1+\uu_2$ belongs to $\textup{X}$ and, recalling that $\bm{\mathcal T}_1$ and $\bm{\mathcal T}_{\infty}$ are the parts of $\bm{\mathcal T}$ in $L^1(\R^d;\C^m)$ and in $L^{\infty}(\R^d;\C^m)$, respectively, we conclude that $(\mu+\bm{\mathcal T})\uu=(\mu+\bm{\mathcal T})(\uu_1+\uu_2)=(\mu+\bm{\mathcal T}_1)\uu_1+(\mu+\bm{\mathcal T}_{\infty})\uu_2=\f_1+\f_2=\f$.
	
Finally, we show that $\mu+\bm{\mathcal T}_p$ is invertible for every $p\in(1,\infty)$. Fix $\f\in L^p(\R^d;\C^m)\subset \textup{X}$ and let $\uu\in D(\bm{\mathcal T})$ be such that $(\mu+\bm{\mathcal T})\uu=\f\in L^p(\R^d;\C^m)$. By Lemma \ref{lem:step1}, we deduce that $\uu\in L^p(\R^d;\C^m)$. Hence, $\uu$ belongs to $D(\bm{\mathcal T}_p)$ and $(\mu+\bm{\mathcal T}_p)\uu=\f$. The estimate $\|(\mu+\bm{\mathcal T}_p)^{-1}\uu\|_p\le \mu^{-1}\|\uu\|_p$ follows again from \eqref{eq:Tp:diss}. The proof is complete.
\end{proof}

\begin{cor}\label{cor:gen:Tp}
	The operator $-\bm{\mathcal T}_p$ with maximal domain $D(\bm{\mathcal T}_p)$ generates a strongly continuous semigroup of contractions on $L^p(\R^d;\C^m)$ for every $p\in[1,\infty)$.
\end{cor}
\begin{proof}
    The assertion follows from \cite[Theorem 3.15]{EN} for $p=1$ and from \cite[Corollary 3.20]{EN} for $p\in(1,\infty)$.   
\end{proof}

Having proved the generation result, we now apply the results of Section \ref{sec:MI} to characterize the domain of the generator. To this end, we first need a density result.

\begin{lemma}\label{lem:core:Tp}
Assume that $\omega, v_{11},\ldots,v_{mm}$ belong to $L^p_{\rm loc}(\R^d)$ for some $p\in [1,\infty)$. Then, $C^{\infty}_c(\R^d;\C^m)$ is a core for the operator $\bm{\mathcal T}_p$.
\end{lemma}
\begin{proof}
We need to show that $C^{\infty}_c(\R^d;\C^m)$ is dense in $D(\bm{\mathcal T}_p)$ with respect to the graph norm. Since $\bm{\mathcal T}_p$ is maximal accretive by Theorem \ref{thm:-T_p:diss}, it suffices (see \cite[Section 5.3]{kato:book}) to verify that $C^{\infty}_c(\R^d;\C^m) \subset D(\bm{\mathcal T}_p)$ and that $(1+\bm{\mathcal T}_p)(C^\infty_c(\R^d;\C^m))$ is dense in $L^p(\R^d;\C^m)$.
	
By Hypothesis \ref{hyp:decomposition} (with $\varepsilon=1$) and the assumptions of this lemma, it follows immediately that all the entries of $V$ belong to $L^p_{\rm loc}(\R^d)$. Since $\a$ and
$\operatorname{div}(\a)$ are locally bounded, it follows that
$C^\infty_c(\R^d;\C^m)\subset D(\bm{\mathcal T}_p)$. 

To prove that $(1+\bm{\mathcal T}_p)(C^\infty_c(\R^d;\C^m))$ is dense in $L^p(\R^d;\C^m)$, we fix a function $\bm{v}\in L^{p'}(\R^d;\C^m)$ such that 
	\begin{equation*}
		0=\int_{\R^d}\langle (1+\bm{\mathcal T}_p)\uu,\bm{v}\rangle dx,\qquad\;\,\uu\in C^\infty_c(\R^d;\C^m).
	\end{equation*}
	This is equivalent to
	\begin{equation*}
		\int_{\R^d}\langle\bm\Delta_\a \uu,{\bm v}\rangle dx =
		\int_{\R^d}\langle\uu,V^*\bm{v}\rangle dx +
		\int_{\R^d}\langle \uu,\bm v\rangle dx,\qquad\;\,\uu\in C^\infty_c(\R^d;\C^m).
	\end{equation*}
	Taking $\uu=\varphi \bm{e}_k$, where $\varphi\in C^{\infty}_c(\R^d;\C)$, we get 
	\begin{equation*}
		\int_{\R^d}\overline{v_k}\Delta_\a\varphi\,dx = \int_{\R^d}\overline{(V^*\bm{v})_k}\varphi\,dx + \int_{\R^d}\overline{v_k}\varphi\,dx
	\end{equation*}
for $k=1,\dots,m$. In addition, the assumption $\omega, v_{11},\ldots,v_{mm}\in L^p_{\rm loc}(\R^d)$ ensures that $(V^*\bm{v})_k\in L^1_{\rm loc}(\R^d)$ and we deduce that $\Delta_\a v_k\in L^1_{\rm loc}(\R^d)$ since $ (V^*\bm{v})_k+v_k\in L^1_{\rm loc}(\R^d)$ for $k=1\dots,m$. This shows that $\bm\Delta_\a\bm{v}-V^*\bm{v}=\bm{v}\in L^{p'}(\R^d;\C^m)$, so that
$\bm{v}\in D(\bm{\mathcal T}^*_{p'})$ and $(1+\bm{\mathcal T}^*_{p'})\bm{v}=\bm{0}$.
	The injectivity of $1+\bm{\mathcal T}^*_{p'}$, see Lemma \ref{lem:step1}, implies that $\bm{v}=\bm{0}$. Thus, we have proved that $(1+\bm{\mathcal T}_p)(C^{\infty}_c(\R^d;\C^m))$ is dense in $L^p(\R^d;\C^m)$.
\end{proof}

We now introduce the realization $\bm{\mathcal{A}}_p$ of $-\bm\Delta_\a+V$ in $L^p(\R^d;\C^m)$ with natural domain
\begin{equation*}
	D(\bm{\mathcal{A}}_p)\coloneqq\{\uu\in L^p(\R^d;\C^m):\bm\Delta_\a\uu, V\uu\in L^p(\R^d;\C^m)\}.
\end{equation*} 

An application of Theorem \ref{th:intro:m1} and Corollary \ref{cor:gen:Tp} yields the following result, which shows that $D(\bm{\mathcal{A}}_p)$ coincides with the Kato maximal domain of the realization of the magnetic Schr\"odinger operator in $L^p(\R^d;\C^m)$. We refer to \cite[Theorem 7.2]{ALLR24} for a detailed proof.

\begin{theo}
\label{thm:caratt_domain}
Under Hypotheses \ref{hyp-operatore}, \ref{hyp:decomposition} and \ref{hyp:magnetic_potential}, the following properties hold true.
\begin{enumerate}[\rm (i)]
\item
$D(\bm{\mathcal{A}}_1)=\{\uu\in L^1(\R^d;\C^m): V\uu\in L^1_{\rm loc}(\R^d;\C^m),\,  (\bm\Delta_\a-V)\uu\in L^1(\R^d;\C^m)\}$;\vskip 1mm
\item 
let $p\in (1,2)$. If $\omega, v_{11},\ldots,v_{mm}$ belong  to $B_p$, then 
\begin{equation*}
D(\bm{\mathcal{A}}_p)=\{\uu\in L^p(\R^d;\C^m): V\uu\in L^1_{\rm loc}(\R^d;\C^m),\,  (\bm\Delta_\a-V)\uu\in L^p(\R^d;\C^m)\};    
\end{equation*}
\item 
let $p\in [2,\infty)$. If $\omega, v_{11},\ldots,v_{mm}$ belong  to $B_p$, then \begin{equation*}
D(\bm{\mathcal{A}}_p)=\{\uu\in L^p(\R^d;\C^m): (\bm\Delta_\a-V)\uu\in L^p(\R^d;\C^m)\} .   
\end{equation*}
\end{enumerate}
In each of the cases (i)-(iii), it holds that $\bm A_p=\bm{\mathcal A}_p=\bm{\mathcal T}_p$ and so the realization $-\bm{\mathcal{A}}_p$ with domain $D(\bm{\mathcal{A}}_p)$ generates the strongly continuous semigroup of contractions $(e^{-t\bm{\mathcal A}_p})_{t\geq0}$.
\end{theo}

\begin{proof}
Fix $p\in [1,\infty)$ as in (i), (ii) or (iii). Corollary \ref{cor:gen:Tp} ensures that $-\bm{\mathcal T}_p$ generates a strongly continuous semigroup of contractions on $L^p(\R^d;\C^m)$.  
In each of the cases (i)-(iii), the entries of $V$ belong to $L^p_{\rm loc}(\R^d)$ by Hypothesis \ref{hyp:decomposition} and
the assumptions on $\omega$, $v_{11},\ldots,v_{mm}$ (see the proof of Lemma \ref{lem:core:Tp} for further details).
By Lemma~\ref{lem:core:Tp}, $C_c^\infty(\R^d;\C^m)$ is a core for $\bm{\mathcal T}_p$. Hence, $\bm{\mathcal A}_p=\bm{\mathcal T}_p$,
and (i) and (ii) follow from the definition of $D(\bm{\mathcal T}_p)$.
If $p\geq2$ then $L^p(\R^d;\C^m)\subset L^{p'}_{\rm loc}(\R^d;\C^m)$. Hence, by H\"older's inequality, $V\uu$ belongs to $L^1_{\rm loc}(\R^d;\C^m)$ for every
$\uu\in L^p(\R^d;C^m)$ and (iii) follows as well.

To complete the proof, we need to check that $\bm{A}_p=\bm{\mathcal A}_p$. For this purpose, we observe that Theorem \ref{th:intro:m1} shows that $\bm{A}_p\subset \bm{\mathcal A}_p$. To prove that the two operators actually coincide, we fix $\bm f\in D(\bm{\mathcal A}_p)$ and consider $\bm g=(1+\bm A_p)^{-1}(\bm f+\bm{\mathcal A}_p\bm f)\in D(\bm A_p)$, which is well-defined since $\bm f+\bm{\mathcal A}_p\bm f\in L^p(\R^d;\C^m)$. From Theorem \ref{th:intro:m1} and Proposition \ref{prop:LP_semigroups}, we infer that
\begin{align*}
-\bm \Delta_\a\bm g+V\bm g=\bm A_p\bm g=\bm f+\bm{\mathcal A}_p\bm f-\bm g=\bm f-\bm \Delta_\a\bm f+V\bm f-\bm g,    
\end{align*}
which means that $\bm h=\bm g-\bm f\in D(\bm{\mathcal T}_p)$ with $(1+\bm{\mathcal T}_p)\bm h=0$. From Lemma \ref{lem:step1} with $\mu=1$, we deduce that $\bm h=\bm{0}$, i.e., $\bm f=\bm g\in D(\bm A_p)$. 
\end{proof}

As a consequence of Remark \ref{rem:loc:rec} and Theorem \ref{thm:caratt_domain}, the Kato maximal domain $D(\bm{\mathcal{A}}_p)$ is actually embedded in $W^{2,p}_{\rm loc}(\R^d;\C^m)$ if $p\in(1,\infty)$, while Lemma \ref{lem:grad:L1} implies that $D(\bm{\mathcal{A}}_1)$ is embedded in $W^{1,q}_{\rm loc}(\R^d;\C^m)$ for every $q\in \left [1,\frac{d}{d-1}\right )$.

\begin{prop}
Let $p\in(1,\infty)$ and assume that $\omega, v_{11},\ldots,v_{mm}\in B_p$.
Then, the semigroup $(e^{-t\bm{A}_p})_{t\ge0}$ is analytic.
\end{prop}

\begin{proof}
Fix $p\in(1,\infty)$. To prove the analyticity of the semigroup generated by $-\bm{A}_p=-\bm{\mathcal{A}}_p$, 
in view of \cite[Chapter I, Section 5.8]{goldstein} and taking into account that $C^{\infty}_c(\R^d,\mathbb{C}^m)$ is a core for $\bm{\mathcal{A}}_p$ by Lemma \ref{lem:core:Tp}, it suffices to show that there exists a positive constant $C_p$ such that 
\begin{equation}\label{eq:regular-diss}
\left|\operatorname{Im} \int_{\R^d}(\bm{\mathcal{A}}_p\uu,\uu)\|\uu\|^{p-2} dx\right|\le  C_p \operatorname{Re}\int_{\R^d}\langle\bm{\mathcal{A}}_p\uu,\uu\rangle\|\uu\|^{p-2} dx,\qquad\;\,\uu\in C_c^\infty(\R^d, \mathbb{C}^m).
\end{equation}

Fix $\uu\in C_c^\infty(\R^d;\C^m)$ and, for $\eps > 0$, consider the function $u_\eps \coloneqq(\|\uu\|^2 + \eps^2)^{\frac{1}{2}}$. Note that
\begin{align}
(i)~\nabla\|\uu\|^2= 2\operatorname{Re}\sum_{j=1}^m\overline{u_j} \nabla_\a u_j,\qquad\;\, (ii)~
\|\nabla\|\uu\|^2\|^2 &\le 4 \|\uu\|^2 \sum_{j=1}^m \|\nabla_\a u_j\|^2.\label{eq:norm:D:|u|:sq}
\end{align}
Integrating by parts, we get
\begin{align*}
&\int_{\R^d} \langle -\bm{\Delta}_{\a}\uu, \uu \rangle u_\eps^{p-2}  dx = \sum_{j=1}^m \int_{\R^d} \langle\nabla_\a u_j,\nabla_\a(u_j u_\eps^{p-2})\rangle dx \\
= &\sum_{j=1}^m \int_{\R^d} \|\nabla_\a u_j\|^2 u_\eps^{p-2}  dx + \frac{p-2}{2}\sum_{j=1}^m \int_{\R^d} u_\eps^{p-4}\overline{u_j}\langle\nabla_\a u_j, \nabla\|\uu\|^2\rangle dx.
\end{align*}
Hence,
\begin{align*}
\int_{\R^d} \langle \bm{\mathcal{A}}_p \uu, \uu \rangle u_\eps^{p-2}  dx= & \sum_{j=1}^m \int_{\R^d} \|\nabla_\a u_j\|^2 u_\eps^{p-2}  dx + \int_{\R^d} \langle V\uu, \uu \rangle u_\eps^{p-2}  dx\notag\\
&+ \frac{p-2}{2}\sum_{j=1}^m \int_{\R^d} u_\eps^{p-4}\overline{u_j}\langle\nabla_\a u_j,\nabla\|\uu\|^2\rangle dx.
\end{align*}
Taking the real part and using \eqref{eq:norm:D:|u|:sq}(i), we obtain
\begin{align}
\operatorname{Re}\int_{\R^d} \langle \bm{\mathcal{A}}_p \uu, \uu \rangle u_\eps^{p-2}  dx 
=& \sum_{j=1}^m \int_{\R^d} \|\nabla_\a u_j\|^2 u_\eps^{p-2}  dx + \int_{\R^d} \re\langle V\uu, \uu \rangle u_\eps^{p-2}dx\notag\\
&+ \frac{p-2}{4}\int_{\R^d} \|\nabla\|\uu\|^2\|^2 u_\eps^{p-4}  dx.\label{eq:real-part}
\end{align}

Using the Cauchy-Schwarz inequality together with \eqref{eq:norm:D:|u|:sq}(ii), we estimate
\begin{align*}
&\left|\int_{\R^d} \operatorname{Im}\langle \bm{\mathcal{A}}_p \uu, \uu \rangle u_\eps^{p-2}  dx\right|\\
\le&\frac{|p-2|}{2}\sum_{j=1}^m \int_{\R^d} u_\eps^{p-4}\abs{u_j}\|\nabla_\a u_j\|\|\nabla\|\uu\|^2\|dx+\int_{\R^d} |\operatorname{Im}\langle V\uu, \uu \rangle| u_\eps^{p-2}dx\\
\le & |p-2|\int_{\R^d}u_{\varepsilon}^{p-4}\|\uu\|^2
\sum_{j=1}^m\|\nabla_{\bm a}u_j|^2dx
+ \kappa\int_{\R^d} \operatorname{Re}\langle V\uu, \uu \rangle u_\eps^{p-2}dx\\
\le & |p-2|\int_{\R^d}u_{\varepsilon}^{p-2}
\sum_{j=1}^m\|\nabla_{\bm a}u_j|^2dx
+ \kappa\int_{\R^d} \operatorname{Re}\langle V\uu, \uu \rangle u_\eps^{p-2}dx\\
\le&\delta\sum_{j=1}^m\int_{\R^d} u_\eps^{p-2} \|\nabla_\a u_j\|^2  dx + \int_{\R^d}\operatorname{Re}\langle V\uu, \uu \rangle dx.
\end{align*}
where $\delta =\max\{|p-2|,\kappa\}$.

We now distinguish two cases, according to the value of $p \in (1,\infty)$.

If $p \in (1,2)$, then \eqref{eq:norm:D:|u|:sq}(ii) yields
\begin{equation*}
(p-2)\int_{\R^d} u_\eps^{p-4}\|\nabla\|\bm u\|^2\|^2  dx \ge 4(p-2)\sum_{j=1}^m \int_{\R^d} u_\eps^{p-2}\|\nabla_\a u_j\|^2  dx
\end{equation*}
so that
\begin{align*}
\operatorname{Re}\int_{\R^d} \langle \bm{\mathcal{A}}_p \uu, \uu \rangle u_\eps^{p-2}dx
\ge & (p-1)\sum_{j=1}^m \int_{\R^d} u_\eps^{p-2}\|\nabla_\a u_j\|^2dx + \int_{\R^d} \operatorname{Re}\langle V\uu, \uu \rangle u_\eps^{p-2}dx\\
\ge &\frac{p-1}{\delta}\left|\operatorname{Im} \int_{\R^d} \langle \bm{\mathcal{A}}_p \uu, \uu \rangle u_\eps^{p-2}  dx\right|.
\end{align*}

If $p\in[2,\infty)$, then the last integral on the right-hand side of \eqref{eq:real-part} is nonnegative. Hence, by \eqref{eq:real-part}, we obtain
\begin{align*}
\operatorname{Re}\int_{\R^d} \langle \bm{\mathcal{A}}_p \uu, \uu \rangle u_\eps^{p-2}  dx 
&\ge \sum_{j=1}^m \int_{\R^d} \|\nabla_\a u_j\|^2 u_\eps^{p-2}  dx + \int_{\R^d} \re\langle V\uu, \uu \rangle u_\eps^{p-2}  dx \\
&\ge \delta^{-1} \left|\operatorname{Im}\int_{\R^d} \langle \bm{\mathcal A}_p \uu, \uu \rangle u_\eps^{p-2}  dx\right|.
\end{align*}

Letting $\varepsilon$ tend to $0$, the dominated convergence theorem yields \eqref{eq:regular-diss} and the proof is complete.
\end{proof}

\section{Examples}\label{sec:exa}

In this section, we provide two examples of potentials $V$ which satisfy our conditions. Further, we show that, if Hypothesis \ref{hyp:decomposition} is not verified, then maximal inequalities may fail. Throughout the section, we denote by $x_1,\ldots,x_d$ the components of $x\in\R^d$.

\subsection{Singular potentials}
Fix $p\in  [1,\infty)$, $\theta\in (0,1)$ and let $V:\R^d\to\R^{m\times m}$ be the matrix-valued function with entries $v_{jk}$ defined by
\begin{align*}
v_{jk}(x)=
\begin{cases}
|x|^{-\alpha_j}\mathds{1}_{B_*(0,1)}(x)+\mathds{1}_{\R^d\setminus B_*(0,1)}(x), & j=k, \\
c_{jk}|x|^{-\beta_{jk}}\mathds{1}_{B_*(0,1)}(x), & j\neq k,
\end{cases}\qquad x\in\R^d,
\end{align*}
where $B_*(0,1)=B(0,1)\setminus\{0\}$, $\beta_{jk}=\theta \alpha_1+(1-\theta)\min\{\alpha_j,\alpha_k\}$ for every $j,k=1,\ldots,m$ and $\alpha_1,\ldots,\alpha_m$ are positive constants such that $\alpha_1<\alpha_2<\dots<\alpha_m<\frac{d}{p}$. Finally, $c_{jk}$ are real constants such that
\begin{align*}
& \mathfrak{C}_+\coloneqq\max_{j=1,\ldots,m}\sum_{k\neq j}|c_{jk}+c_{kj}|<2,\qquad\;\,\mathfrak{C}_-\coloneqq\max_{j=1,\ldots,m}\sum_{k\neq j}|c_{jk}-c_{kj}|>0.
\end{align*}

Clearly, each function $v_{jj}$ belongs to $L^p_{\rm loc}(\R^d)$ and, if $p\in(1,\infty)$, then $v_{jj}\in B_p$, for every $j=1,\dots,m$. 
Moreover, since $|x|^{-\beta_{jk}}\le |x|^{-\frac{\alpha_j+\alpha_k}{2}}$, for every $j,k=1,\ldots,m$, with $j\neq k$, and every $x\in B_*(0,1)$, it follows that
\begin{align*}
\langle V_S(x)\xi,\xi\rangle\geq & \sum_{j=1}^m|x|^{-\alpha_j}|\xi_j|^2-\frac12\sum_{j\neq k}\left|c_{jk}+c_{kj}\right||x|^{-\beta_{jk}}|\xi_j||\xi_k| \\
\ge & \sum_{j=1}^m|x|^{-\alpha_j}|\xi_j|^2-\frac14\sum_{j\neq k}\left|c_{jk}+c_{kj}\right|(|x|^{-\alpha_{j}}|\xi_j|^2+|x|^{-\alpha_k}|\xi_k|^2) \\
\ge & \bigg (1-\frac{1}{2}\mathfrak{C}_+\bigg )\sum_{j=1}^m|x|^{-\alpha_j}|\xi_j|^2
\end{align*}
for every $\xi\in\C^m$ and every $x\in B_*(0,1)$,
and, trivially, $\langle V_S(x)\xi,\xi\rangle=|\xi|^2$ for every $\xi\in \C^m$ and every $x\in \R^d\setminus B_*(0,1)$. Hence, Hypothesis \ref{hyp-operatore}(ii) is satisfied with $\omega=\left (1-\frac{1}{2}\mathfrak{C}_+\right )v_{11}$. Clearly, $\omega\in B_p$ if $p\in(1,\infty)$.

Moreover, arguing as above we obtain 
\begin{align*}
|\langle V_A(x)\xi,\xi\rangle|
\le \frac{\mathfrak{C}_-}{2} \sum_{j=1}^m|x|^{-\alpha_j}|\xi_j|^2,\qquad\;\,\xi\in\C^m,\;\,x\in B_*(0,1).
\end{align*}
and it follows that Hypothesis \ref{hyp-operatore}(iii) holds with $\kappa=\frac{\mathfrak{C}_-}{2-\mathfrak{C}_+}$.
 
Finally, applying Young's inequality, we get
\begin{align*}
\|R(x)\xi\|
&\le   \sum_{j\neq k}|c_{jk}||x|^{-\beta_{jk}}|\xi_k|\\
&\le \sum_{j\neq k}|c_{jk}|\Big(\theta\varepsilon^{-\frac{\theta}{1-\theta}}|x|^{-\alpha_1}|\xi_k|+\varepsilon(1-\theta)|x|^{-\alpha_k}|\xi_k|\Big) \\
&\le  m^{\frac32}\max_{j\neq k}|c_{jk}|\Big (\varepsilon\|D(x)\xi\|+\varepsilon^{-\frac{\theta}{1-\theta}}v_{11}(x)\|\xi\|\Big )
\end{align*}
for every $x\in B_*(0,1)$, $\xi\in\C^m$ and $\varepsilon>0$. Clearly, this estimate is valid also for $x\in\R^d\setminus B_*(0,1)$, since therein $R$ identically vanishes.
Noticing that $\omega$ is a multiple of $v_{11}$, we conclude that Hypothesis \ref{hyp:decomposition} is also satisfied. 

\subsection{Polynomial potentials}
Let
\begin{align*}
V(x)&=
\begin{pmatrix}
1+|x|^2 & (1+|x|^2)(2+x_1^2)\\[1mm]
-2(1+|x|^2) & (1+|x|^2)(1+x_1^2)^2
\end{pmatrix},
\qquad\;\,
\bm a(x)=(0,x_1,0,\ldots,0),
\quad\;\,x\in\R^d,
\end{align*}
where $d\ge2$. Hypotheses \ref{hyp-operatore} are satisfied with
$\omega(x)=\frac12(1+|x|^2)$ for every $x\in\R^d$ and $\kappa=4$. Indeed, for every
$x\in\R^d$ and $\xi\in\C^2$, we can estimate
\begin{align*}
(1+|x|^2)x_1^2|\xi_1||\xi_2|
&\le \frac{1}{2}(1+|x|^2)|\xi_1|^2
  +\frac{1}{2}(1+|x|^2)(1+x_1^2)^2|\xi_2|^2.
\end{align*}
It follows that
\begin{align*}
\langle V(x)\xi,\xi\rangle
\ge \frac12(1+|x|^2)
  \big[|\xi_1|^2+(1+x_1^2)^2|\xi_2|^2\big]
 \ge \omega(x)\|\xi\|^2
\end{align*}
and 
\begin{align*}
|\operatorname{Im}\langle V(x)\xi,\xi\rangle|\le (1+|x|^2)(4+x_1^2)|\xi_1||\xi_2|
\le 2(1+|x|^2)\big[|\xi_1|^2+(1+x_1^2)^2|\xi_2|^2\big]
\end{align*}
for every $\xi\in\C^2$.
Hypothesis \ref{hyp:magnetic_potential} is also satisfied, since
$\bm a$ is a smooth function and has zero divergence.

As far as Hypothesis~\ref{hyp:decomposition} is concerned, we observe
that, for every $\varepsilon\in(0,\sqrt{2})$, we can estimate
\begin{align*}
\|R(x)\xi\|
\le &\ 2(1+|x|^2)|\xi_1|
     +(1+|x|^2)(2+x_1^2)|\xi_2|\\
=&\ \frac{\sqrt{2}}{2}\varepsilon(1+|x|^2)|\xi_1|
   +(4-\sqrt{2}\varepsilon)\omega(x)|\xi_1|\\
&\ +2^{-\frac{1}{4}}\varepsilon^{\frac{1}{2}}(1+|x|^2)^{\frac{1}{2}}(1+x_1^2)|\xi_2|^{\frac{1}{2}}\cdot 2^{\frac{1}{4}}\varepsilon^{-\frac{1}{2}}(1+|x|^2)^{\frac{1}{2}}|\xi_2|^{\frac{1}{2}}
   +2\omega(x)|\xi_2|\\
\le &\ \frac{\sqrt{2}}{2}\varepsilon\big[(1+|x|^2)|\xi_1|+(1+|x|^2)(1+x_1^2)^2|\xi_2|\big]\\
&\ +(4-\sqrt{2}\varepsilon)\omega(x)|\xi_1|+\bigg (2+\frac{\sqrt{2}}{2\varepsilon}\bigg )\omega(x)|\xi_2|\\
\le &\ \varepsilon \|D(x)\xi\|+C_{\varepsilon}\omega(x)\|\xi\|
\end{align*}
for every $x\in\R^d$ and $\xi\in\mathbb C^2$, where
$C_{\varepsilon}=\max\{2(2\sqrt{2}-\varepsilon),2\sqrt{2}+\varepsilon^{-1}\}$.
Thus, Hypothesis~\ref{hyp:decomposition} holds.

Note that for every $t>0$,
$\|D(t\bm{e}_2)\bm{e}_2\|=1+t^2$ and 
$\|R(t\bm{e}_2)\bm{e}_2\|=2(1+t^2)$. Hence, $R$ is not a small perturbation of $D$.
On the other hand, $R$ cannot be bounded by a constant multiple of $\omega$,
since $\|R(x)\bm{e}_2\|=2(2+x_1^2)\omega(x)$ for every $x\in\R^d$.

As is well known, the functions $\omega$, $v_{11}$ and $v_{22}$ belong to $B_{\infty}$, and therefore to $B_p$ for every $p\in[1,\infty)$, since they are polynomials.
Consequently, the maximal estimates and domain characterization in Sections \ref{sec:MI} and \ref{sec:GR} apply.

The example does not satisfy the comparability assumptions used in
\cite{ALMR21,ALMR22}. In fact, if a scalar function $v$ and a positive
constant $K$ satisfied the conditions
$\langle V(x)\xi,\xi\rangle\ge v(x)\|\xi\|^2$
and $\|V(x)\xi\|\le Kv(x)\|\xi\|$ for every $x\in\R^d$ and
$\xi\in\R^2$, then writing the first condition with $x=t\bm{e}_1$, $\xi=\bm{e}_1$ would give $v(t\bm{e}_1)\le (1+t^2)$, whereas the second condition with $x=t\bm{e_1}$, $\xi=\bm{e}_2$ would give $v(t\bm{e}_1)\ge K^{-1}(1+t^2)^3$, which is a contradiction.
Moreover, $V$ is not symmetric, in contrast with the potentials treated in \cite{ALLR24,ALLOR26}.

This example does not satisfy either of the alternative assumptions on the potential in
\cite[Theorem~4.4]{ALM25}. The first condition in that paper requires, in particular, that the functions $(\partial_iV)V^{-\alpha}$
be bounded for some $\alpha\in (0,1)$, an assumption that our example does not satisfy. Indeed, for every $\alpha\in[0,1)$,
the matrix 
$(t^2+2)^{\alpha-1}
\partial_1V(\bm{e}_1+t\bm{e}_2)
(V(\bm{e}_1+t\bm{e}_2))^{-\alpha}$ converges to
a nonzero matrix as $t$ tends to $\infty$.
Thus the matrix-valued function $\partial_1V(\bm{e}_1+t\bm{e}_2)
(V(\bm{e}_1+t\bm{e}_2))^{-\alpha}$ is unbounded in $[0,\infty)$ for every $\alpha\in[0,1)$.

The other condition in \cite{ALM25} is not satisfied either, since it requires a function $v\in W^{2,\infty}_{\rm loc}(\R^d)$, a positive
constant $c$ and an exponent $\gamma\in(0,1)$ such that
$|v_{ii}-v|\le cv^\gamma$ on $\R^d$ for $i\in\{1,2\}$.
Since $v_{22}(t\bm{e}_1)$ diverges to $\infty$ as
$t$ tends to $\infty$, this would imply that also $v(t\bm{e}_1)$ diverges to $\infty$ at infinity.
As a byproduct,
$(v(t\bm{e}_1))^{-1}v_{11}(t\bm{e}_1)$
and $(v(t\bm{e}_1))^{-1}v_{22}(t\bm{e}_1)$
would tend to $1$ as $t$ tends to $\infty$. But this would imply that $v_{11}$ and $v_{22}$ have the same behaviour at infinity, which is not the case.

\subsection{Failure of maximal inequalities without Hypothesis \ref{hyp:decomposition}}
Let $\bm{a}\in L^2_{\rm loc}(\R^d;\R^d)$ and let the potential $V:\R^d\to \R^{2\times 2}$ be defined by
\begin{align*}
 V(x)=\begin{pmatrix}
1+x_1^2 & v(x_1) \\ 0 & 1     
 \end{pmatrix}   
\end{align*}
for every $x\in\R^d$, where
$v(t)=b''(t)-(1+t^2)b(t)$ and $b(t)=\frac{1}{5}(1+t^2)^{-\frac{1}{2}}\cos(2^{-1}t^2)$ for every $t\in\R$. 

Since $|b(t)|\le \frac{1}{5}(1+t^2)^{-\frac12}$ and $|b''(t)|\le \frac{4}{5}(1+t^2)^{\frac12}$ for every $t\in\R$, we obtain $|v(x_1)|\le (1+x_1^2)^{\frac12}$ for every $x_1\in\R$. It follows that
\begin{align*}
\langle V_S(x)\xi,\xi\rangle 
& \geq  (1+x_1^2)|\xi_1|^2+|\xi_2|^2-|v(x_1)|\xi_1||\xi_2| \\
& \geq  (1+x_1^2)|\xi_1|^2+|\xi_2|^2-\frac12(1+x_1^2)|\xi_1|^2-\frac12|\xi_2|^2 \\
& \geq \frac12(1+x_1^2)|\xi_1|^2+\frac12|\xi_2|^2
\end{align*}
and
\begin{equation*}
|\langle V_A(x)\xi,\xi\rangle|
\le |v(x_1)||\xi_1||\xi_2|\le 
\frac12(1+x_1^2)|\xi_1|^2+\frac12|\xi_2|^2\le\langle V_S(x)\xi,\xi\rangle
\end{equation*}
for every $x\in\R^d$ and every $\xi\in\C^2$. Hence, Hypotheses \ref{hyp-operatore}(ii)-(iii) are satisfied with $\omega=\frac12$ and $\kappa=1$. Further, $\omega$ and the entries of $V$ on the main diagonal belong to $B_\infty$.

However, Hypothesis \ref{hyp:decomposition} is not satisfied. Indeed, the function 
$\varepsilon\|D(\cdot
)\bm{e}_2\|+C\omega\|\bm{e}_2\|$ is bounded in $\R^d$ for every $\varepsilon, C>0$, whereas $\|R(\cdot)\bm{e}_2\|$ is unbounded in $\R^d$ since 
\begin{align*}
\|R(x)\bm{e}_2\|\ge |b''(x_1)-(1+x_1^2)b(x_1)|
=\frac{2}{5} (1+x_1^2)^{\frac{1}{2}}\cos(2^{-1}x_1^2)+h(x_1),\qquad\;\, x\in\R^d, 
\end{align*}
where $h$ denotes a continuous function that converges to $0$ as $|x_1|$ tends to $\infty$.

We now show that the maximal inequalities of Theorem \ref{th:intro:m1} fail for this potential. For this purpose, we fix $p\in [1,\infty)$, $\eta\in C^\infty_c(\R^d)$ be such that $\mathds{1}_{B(0,4\sqrt{\pi})}\le\eta\le\mathds{1}_{B(0,8\sqrt{\pi})}$, and, for every $n\in\N$ and $x\in\R^d$, we define $\eta_n(x)=\eta(x-2n\sqrt{\pi}\bm e_1)$ and 
$\bm u_n(x)=\eta_n(x)(b(x_1),1)$. Notice that $\|(\bm \Delta\bm u_n-V\bm u_n)(x)\|\le C\mathds{1}_{B(2n\sqrt{\pi}\bm{e_1},8\sqrt{\pi})}(x)$ for every $x\in\R^d$ and some positive constant $C$, independent of $n$, since $b$ and $b'$ are bounded in $\R$ and the sup-norms of $\eta_n$ and its first- and second-order derivatives are independent of $n$.
It thus follows that $\sup_{n\in\N}\|-\bm \Delta\bm u_n+V\bm u_n\|_p<\infty$. We claim that $\sup_{n\in\N}\|V\bm u_n\|_p=\infty$. This will imply that the 
maximal inequalities in Theorem \ref{th:intro:m1} fail for every $p\in[1,\infty)$.
To prove the claim, we note that, since $\eta_n=1$ on $B(2n\sqrt{\pi}\bm e_1,4\sqrt{\pi})$,
\begin{align*}
\|V\bm u_n\|_p^p
\ge & \int_{\R^d}|\eta_n(x)|^p|b''(x_1)|^pdx\\
\ge &\int_{B(2n\sqrt{\pi}\bm e_1,4\sqrt{\pi})}|b''(x_1)|^pdx \\
\ge & \int_{2(n-1)\sqrt{\pi}}^{2(n+1)\sqrt{\pi}}|b''(x_1)|^pdx_1\int_{B(0,2\sqrt{\pi})}dx_2\cdots dx_d.
\end{align*}
Since
$|b''(t)+\frac{1}{5}t\cos(2^{-1}t^2)|\le (1+t^2)^{-\frac{1}{2}}$ for every $t\geq 1$,  
and $(s+t)^p\le 2^{p-1}(s^p+t^p)$ for every $s,t>0$, we infer that for $n>1$, 
\begin{align}
\int_{2(n-1)\sqrt{\pi}}^{2(n+1)\sqrt{\pi}} |b''(t)|^pdt
&\ge  2^{1-p}5^{-p}\int_{2(n-1)\sqrt{\pi}}^{2(n+1)\sqrt{\pi}}|t\cos(2^{-1}t^2)|^pdt-\int_{2(n-1)\sqrt{\pi}}^{2(n+1)\sqrt{\pi}}\frac{1}{(1+t^2)^\frac p2}dt\notag \\
&\ge  2 \cdot 5^{-p}(n-1)^p\pi^{\frac{p}{2}}\int_{2(n-1)\sqrt{\pi}}^{2(n+1)\sqrt{\pi}}|\cos(2^{-1}t^2)|^p dt-2^{2-p}(n-1)^{-p}\pi^{\frac{1-p}{2}}.
\label{stima-n-1}
\end{align}
Notice that
\begin{align}
\int_{2(n-1)\sqrt{\pi}}^{2(n+1)\sqrt{\pi}} |\cos(2^{-1}t^2)|^p dt & =  \int_{2(n-1)^2\pi}^{2(n+1)^2\pi}\frac{|\cos(s)|^p}{\sqrt {2s}}ds\notag\\
& \ge \frac{1}{\sqrt{2\pi}(n+1)}
\int_{2(n-1)^2\pi}^{2(n+1)^2\pi} |\cos(s)|^pds\notag\\
& =\frac{1}{\sqrt{2\pi}(n+1)}\sum_{k=2(n-1)^2}^{2(n+1)^2-1}\int_{k\pi}^{(k+1)\pi} |\cos(s)|^pds\notag\\
& =\frac{1}{\sqrt{2\pi}(n+1)}\sum_{k=2(n-1)^2}^{2(n+1)^2-1}\int_0^{\pi} |\cos(s)|^pds\notag\\
& \ge \frac{4}{\sqrt{2\pi}}\int_0^{\pi} |\cos(s)|^pds.
\label{stima-n-2}
\end{align}
From \eqref{stima-n-1} and \eqref{stima-n-2} the claim follows.

\end{document}